\pdfoutput=1
\documentclass{siamart250211}

\usepackage{amssymb}
\usepackage{algorithm}
\usepackage{algpseudocode}

\usepackage{booktabs}
\usepackage{graphicx}
\usepackage{placeins}

\AtBeginDocument{%
  \crefname{algorithm}{Algorithm}{Algorithms}%
  \Crefname{algorithm}{Algorithm}{Algorithms}%
  \crefformat{equation}{(#2#1#3)}%
  \Crefformat{equation}{(#2#1#3)}%
  \crefrangeformat{equation}{(#3#1#4)--(#5#2#6)}%
  \Crefrangeformat{equation}{(#3#1#4)--(#5#2#6)}%
  \crefmultiformat{equation}{(#2#1#3)}%
    { and~(#2#1#3)}{, (#2#1#3)}{, and~(#2#1#3)}%
  \Crefmultiformat{equation}{(#2#1#3)}%
    { and~(#2#1#3)}{, (#2#1#3)}{, and~(#2#1#3)}%
}

\newcommand{\bbR}{\mathbb{R}}
\newcommand{\be}{\begin{equation}}
\newcommand{\ee}{\end{equation}}
\newcommand{\ba}{\begin{aligned}}
\newcommand{\ea}{\end{aligned}}
\newcommand{\lp}{\left(}
\newcommand{\rp}{\right)}
\newcommand{\eps}{\varepsilon}
\newcommand{\half}{\tfrac{1}{2}}
\DeclareMathOperator{\erf}{erf}
\DeclareMathOperator{\erfc}{erfc}
\DeclareMathOperator{\sgn}{sgn}
\renewcommand{\Re}{\operatorname{Re}}
\renewcommand{\Im}{\operatorname{Im}}

\newcommand{\x}{\boldsymbol{x}}
\newcommand{\y}{\boldsymbol{y}}
\newcommand{\xstar}{\x_{*}}
\newcommand{\bX}{\boldsymbol{X}}
\newcommand{\bdy}{\Gamma}
\newcommand{\bdypatch}{P}
\newcommand{\Npat}{N_{\mathrm{patches}}}
\newcommand{\Nbdy}{N}
\newcommand{\Nexp}{N_{\mathrm{e}}}
\newcommand{\nor}[1][\y]{\boldsymbol{\nu}_{#1}}

\newcommand{\sig}{\sigma}
\newcommand{\mux}{\mu}
\newcommand{\op}[1]{\mathcal{#1}}
\newcommand{\Sop}{\op{S}}
\newcommand{\Dop}{\op{D}}

\newcommand{\Czero}{C_0}
\newcommand{\win}{\phi}
\newcommand{\antider}{\Phi}
\newcommand{\Rslp}{R_{\rm S}}
\newcommand{\Rdlp}{R_{\rm D}}
\newcommand{\dlpnum}{\Theta}
\newcommand{\dcut}{\delta}
\newcommand{\reg}{m}
\newcommand{\Jord}{q}

\newcommand{\MollS}{\Sop^{\rm moll}}
\newcommand{\MollD}{\Dop^{\rm moll}}
\newcommand{\SmS}{\Sop^{\rm sm}}
\newcommand{\SmD}{\Dop^{\rm sm}}
\newcommand{\DiffS}{\Sop^{\rm diff}}
\newcommand{\DiffD}{\Dop^{\rm diff}}
\newcommand{\LocS}{\Sop^{\rm loc}}
\newcommand{\LocD}{\Dop^{\rm loc}}

\newcommand{\PS}{P_{\rm S}}
\newcommand{\Lbasis}{P^{*}}

\newsiamremark{remark}{Remark}

\title{DMK-accelerated regularized quadrature for Laplace layer potentials
  in three dimensions}

\headers{DMK-accelerated regularized quadrature for layer potentials}{S. Jiang and L. Greengard}

\author{
  Shidong Jiang\thanks{Center for Computational Mathematics,
  Flatiron Institute, Simons Foundation, New York, NY 10010.
  Email: \texttt{sjiang@flatironinstitute.org}.}
  \and
  Leslie Greengard\thanks{Center for Computational Mathematics,
  Flatiron Institute, Simons Foundation, New York, NY 10010, and Courant
  Institute School of Mathematics, Computing, and Data Science, New York
  University, New York, NY 10012.
  Email: \texttt{lgreengard@flatironinstitute.org}.}
}

\begin{document}
\maketitle

\begin{abstract}
We present a fast algorithm for the high-order accurate evaluation of
harmonic layer potentials on and near surfaces in three dimensions,
built on the dual-space multilevel kernel-splitting (DMK) framework.
The method, DMK-accelerated regularized quadrature (DRQ), combines a
hierarchical fast algorithm with recent work on kernel regularization.
The main idea is to express the Green's function as a telescoping sum
of more and more localized kernels.  All terms but the last are smooth,
and DMK handles them with standard quadrature rules.  The last term, the
residual kernel, retains the singularity of the Green's function but is
localized.  DRQ replaces it by a regularized kernel whose integrals
against smooth densities match those of the residual to high order.
DMK itself is fully adaptive, so the residual kernel can appear at
different scales in different regions.  In DRQ, we first add difference
kernels to the smooth contribution so that the residual kernel is the
same in the neighborhood of any target.  We then integrate the
regularized kernel there, with no target-specific transformation. Using
the prolate window of DMK, this neighborhood has about a third of the
area that the Gaussian window of existing kernel regularizations
requires. Existing kernel regularization methods have been limited to
uniform or quasi-uniform meshes.  The use of difference kernels lets
DRQ handle adaptive meshes and, hence, engineering and industrial
problems whose surfaces have multiscale features.
At comparable accuracy, DRQ computes its local corrections up to an
order of magnitude faster than existing approaches.
\end{abstract}



\section{Introduction}
\label{sec:intro}

We consider the evaluation of the Laplace single and double layer
potentials
\be
\label{eq:intro-layer}
  \Sop[\sig](\x)=\int_{\bdy}\frac{\sig(\y)}{4\pi|\x-\y|}\,dS_{\y},
  \qquad
  \Dop[\mux](\x)=\int_{\bdy}\frac{\nor[\y]\cdot(\x-\y)}{4\pi|\x-\y|^3}\,
  \mux(\y)\,dS_{\y},
\ee
on and near a smooth closed surface $\bdy\subset\bbR^3$ with outward
unit normal $\nor[\y]$.  Whether a boundary integral equation is solved
by an iterative method such as GMRES~\cite{saad-gmres-1986} or by a
fast direct
solver~\cite{ho2016cpam1,minden-str_scel-2017}, it is
first discretized by a high-order quadrature for such potentials at the
nodes of a mesh defining $\bdy$.  In addition, one often needs to evaluate the
potential at targets close to $\bdy$, either because one wants to sample the field there or because the domain
is complicated and nearby surfaces nearly touch.

Fast algorithms, such as fast multipole
methods~\cite{Greengard-thesis-1987,GrRo-fmm-1987}, hierarchical
matrices~\cite{hackbusch-h-1999}, multilevel
summation~\cite{brandt1990multilevel}, FFT-based
methods~\cite{phillips1997}, and the recent dual-space multilevel
kernel-splitting (DMK) framework~\cite{jiang2025cpam}, evaluate the
discretized potentials in linear or nearly linear time.  The main
difficulty is that the integrand is singular or
nearly singular at targets on or near the surface, where smooth
quadrature rules lose their accuracy.  The dominant approach corrects
the fast summation near each target with a specialized quadrature.  The
Duffy transformation~\cite{Duffy} and polar coordinate
methods~\cite{bruno2001fast} remove the singularity by a change of
variables.  Generalized Gaussian
quadrature~\cite{bremer_2012c,bremer_2013} and corrected trapezoidal
rules~\cite{WuMartinsson2021,WuMartinsson2023} adapt the weights to the
position of the target.  Locally corrected
quadrature~\cite{greengard2021fast} subdivides nearby patches
adaptively, quadrature by expansion~\cite{klockner_2013} expands the
potential about a center off the surface, and recursive reduction
quadrature~\cite{jiang2026cpam} reduces the integrals to line integrals
by the generalized Stokes theorem.  These corrections are fitted to each
target, and constructing them can take several times longer than the
fast summation~\cite[Sec.~5.3]{jiang2026cpam}.

Splitting the kernel into smooth and singular, but localized, components
leads to a rather different set of schemes.  Using the two-dimensional
analog of the classical Ewald splitting, we showed in~\cite{jiang2025jcp2}
that both volume and layer potentials can be computed accurately in two
dimensions (without spatial adaptivity) using the nonuniform
FFT~\cite{finufft,nufft2,nufft3,nufft8} for the smooth part and dyadic
refinement, together with asymptotics, for the singular part.
(See~\cite{strain92} for an earlier proposal along these lines
and~\cite{gartner2026} for an extension to the modified Helmholtz
equation.)  There are close connections to ongoing work on heat
potentials~\cite{greengard_jiang_wang_heat,greengard1990cpam,li09,wang2019acom,jiang2019arxiv}.
The drawback of these asymptotics is that they cannot be carried out to
very high order, as the terms involve higher and higher order
derivatives of the density and of the surface itself.

Rather than evaluating an asymptotic expansion, kernel regularization
replaces the localized singular kernel with a localized smooth kernel
that has the same low-order moments, so that the integrals of the two
kernels against smooth densities agree to high order in the
regularization parameter $\dcut$.  With $\dcut$ tied to the mesh size, the
regularization error decreases at a high order under mesh
refinement~\cite{beale2024extrapolated,beale2025high}.  Early work made
this replacement only on the
surface~\cite{beale2004grid,beale2016simple,tbjcp}, but recent work has
extended this to targets near the surface~\cite{beale2025high}, with
errors of order three, five, or seven.  The on surface construction has
also been extended to the Helmholtz equation~\cite{faria2026hyper}.

A useful feature of kernel regularization, in addition to avoiding
singular quadrature, is that the resulting local kernel is still a radial
function, well resolved by oversampling the original quadrature by a fixed
factor.  This avoids the need for target-specific coordinate
transformations as in the quadratures above.  The literature
on kernel regularization, however, relies on a single value of $\dcut$
over the entire surface, implicitly assuming a uniform or quasi-uniform
mesh~\cite{beale2004grid,beale2024extrapolated,beale2025high,beale2016simple,
faria2026hyper,siebor-tlupova,tbjcp}.

In this paper, we combine high-order kernel regularization with DMK.
In order to permit multiscale geometries and adaptive meshes, DMK begins
with a telescoping kernel splitting and a hierarchical oct-tree data
structure, with the box size halved from one level to the
next~\cite{jiang2025cpam}:
\be
\label{eq:telescope}
  \frac1r=\frac{\antider(r/(2^L\dcut))}{r}
  +\sum_{\ell=0}^{L-1}\frac{\antider(r/(2^{L-\ell-1}\dcut))-\antider(r/(2^{L-\ell}\dcut))}{r}
  +\frac{1-\antider(r/\dcut)}{r},
\ee
where $\antider$ is the antiderivative of the window of DMK
(\cref{sec:prolate}).  The level $\ell$ of the tree has the scale
$2^{L-\ell}\dcut$, from $2^L\dcut$ at the root to $\dcut$ at the finest
level $L$.  For now, it suffices to know that the first
term is smooth and that the last term vanishes for
$r\ge\dcut$.  The terms in the sum are called \emph{difference kernels}.
They are smooth as well, but more and more localized at finer levels.  Only the last term is singular, and it defines the \emph{residual
kernel}.  The sum of the other terms is the \emph{mollified kernel}
$\antider(r/\dcut)/r$.  DMK sums all terms except the residual kernel in
linear time using a hierarchy of localized plane-wave
expansions, and (for point sources) treats the residual kernel directly.
For layer potentials on a quasi-uniform mesh, we modify DMK so that it
splits the kernel for each source down to the scale $2\dcut$ and sums the
last difference kernel directly near each target.  We replace the
residual kernel by a local regularized kernel and integrate it with a smooth
quadrature rule on the nearby patches.

The critical feature of DMK that permits adaptive discretization is that,
as in other hierarchical fast algorithms, the finest scale can vary over
the domain.  In the adaptive setting, each patch (surface triangle) is
associated with a level determined by its size, and we modify DMK so that
the kernel for each source is split down to a cutoff proportional to the
size of its patch {\em and no finer}.
From the point of view of a target,
nearby patches may then be associated with different levels.
To bound the work near each target, we assume
that the surface discretization varies gradually enough that the levels
of adjacent patches differ by at most one. After the smooth contributions
have been accounted for by DMK, the residual
kernels on patches at different levels have
different cutoffs.
Thus, before invoking the regularized quadrature, which requires a
single cutoff about each target, we need to \emph{reconcile} the near
field.  By reconcile, we mean that we
identify the finest level among the nearby patches and integrate
difference kernels on the coarser ones until the residual kernels of all
nearby patches have the same cutoff (\cref{sec:adaptive}).  At that point, we integrate the density against
the local regularized kernel on source patches oversampled by a fixed
factor.  We refer to the resulting scheme as \emph{DMK-accelerated
regularized quadrature} (DRQ).

Besides permitting adaptivity, our scheme has two
other novel features.  First, we use the prolate spheroidal wave function
of order zero as the window rather than a Gaussian.  At the same
resolution of the mollified kernel, this reduces the area over which the
difference kernel and the local regularized kernels are summed directly
by a factor of about three compared to the Gaussian window
(\cref{sec:num-gaussian}).  Second, we evaluate the double layer potential
near the surface without density subtraction (\cref{thm:dlp-near}),
whereas the regularization of~\cite{beale2025high} is applied to the
density minus its value at the closest surface point, and the double layer
potential of this constant density is added in closed form.

On the benchmark examples of~\cite{jiang2026cpam}, DRQ attains accuracy
comparable to that of the recently developed recursive reduction
quadrature.  For the stellarator, DRQ computes its local corrections
up to an order of magnitude faster, and on adaptive meshes it runs on the
surface nearly as fast as on quasi-uniform ones.  In an iterative solver, one
can store the direct sums near each target as sparse matrices whose storage cost is
proportional to the number of surface nodes.  Once they are stored, each iteration costs
little more than one DMK evaluation (\cref{sec:num-pins}).  To support
reproducible evaluation, we release an open-source code
\texttt{DRQ}~\cite{DRQcode} together with the programs that produce our
numerical results.

The analytical foundations of the method are described in
\cref{sec:apparatus,sec:method}.  \Cref{sec:algorithm} presents DRQ on
quasi-uniform and adaptive meshes.  \Cref{sec:numerics} reports our
numerical results, and \cref{sec:conclusions} discusses extensions to
other operators and kernels.

\section{Analytical apparatus}
\label{sec:apparatus}

DMK splits the kernel with the prolate spheroidal wave function of order
zero (\cref{sec:prolate,sec:split}), and DRQ regularizes the residual
kernel with the same function (\cref{sec:method}).  The
regularization and its error analysis rest on an expansion of surface
integrals of radial kernels about a point (\cref{sec:local-expansion}).

\subsection{Prolate spheroidal wave functions}
\label{sec:prolate}

Let $\psi_0^c$ denote the prolate spheroidal wave function of order
zero with bandlimit $c>0$.  It can be defined as the eigenfunction whose
eigenvalue has the largest magnitude among those of the integral operator
on $L^2[-1,1]$ with the kernel $e^{\mathrm ic\,zt}$~\cite{osipov2013,xiao2001prolate}.  It is even and positive
on $[-1,1]$ and will be referred to as a \emph{window} function.

Let $\eps$ denote the requested accuracy.  As
in~\cite[Sec.~3.7]{jiang2025cpam}, we choose the bandlimit $c$ such that
$\psi_0^c(1)\approx\eps\,\psi_0^c(0)$ and truncate the window at $t=1$.

The normalized window and its antiderivative are
\be
\label{eq:window}
  \win(t)=\begin{cases}\psi_0^c(t)/\Czero,&0\le t\le1,\\
  0,&t>1,\end{cases}
  \qquad
  \Czero=\int_0^1\psi_0^c(t)\,dt,
\ee
\be
\label{eq:antider}
  \antider(t)=\int_0^{\min(t,1)}\win(\tau)\,d\tau .
\ee
Thus $\antider(0)=0$, $\antider=1$ on $[1,\infty)$, and $\antider'=\win$
on $(0,1)$.  As $\psi_0^c$ is even and entire~\cite{osipov2013}, $\antider$ extends
to an odd analytic function on $[-1,1]$ and $\antider(t)/t$ to an even
one.

\subsection{The kernel split of DMK}
\label{sec:split}

From now on, we fix the cutoff $\dcut>0$ at each target and measure
distances in units of $\dcut$,
\be
\label{eq:t-of-r}
  t=\frac{r}{\dcut},\qquad r=|\x-\y|.
\ee
Applying the window to the kernel $1/r$ gives the (single-level)
splitting~\cite{jiang2025cpam}
\be
\label{eq:kernel-split}
  \frac1r
  =\frac1{\dcut}\left[
      \frac{\antider(t)}{t}+\Rslp(t)\right],
  \qquad
  \Rslp(t)=\frac{1-\antider(t)}{t}.
\ee
In units of $1/\dcut$, the mollified kernel is $\antider(t)/t$ and the
residual kernel is $\Rslp(t)$.  Since $\antider(t)/t$ is even and analytic on $[-1,1]$ and
equals $1/t$ for $t\ge1$, the mollified kernel is smooth in the ball $r<\dcut$ and
coincides with the kernel outside it.  The residual kernel retains the
$1/t$ singularity at $t=0$ and vanishes for $t\ge1$.

The double layer kernel is the derivative of $1/r$ in the direction of
a unit vector $\nor[\y]$ at the source.  Since
$\nabla_{\y}t=-(\x-\y)/(\dcut r)$, differentiating the mollified kernel
gives
\be
\label{eq:dlp-split}
  \nor[\y]\cdot\nabla_{\y}\!\lp\frac1{\dcut}\frac{\antider(t)}{t}\rp
  =\frac{\nor[\y]\cdot(\x-\y)}{\dcut^3}\,
    \frac{\dlpnum(t)}{t^3},
  \qquad
  \dlpnum(t)=\antider(t)-t\,\win(t),
\ee
and the residual of the double layer kernel is
$\dcut^{-3}\,\nor[\y]\cdot(\x-\y)\,\Rdlp(r/\dcut)$, with
\be
\label{eq:RD-def}
  \Rdlp(t)=\frac{1-\dlpnum(t)}{t^3}
  =\frac{1-\antider(t)+t\,\win(t)}{t^3}.
\ee
The functions $\antider$ and $t\,\win(t)$ are odd and agree to first order
at $t=0$.  The numerator $\dlpnum(t)$ is therefore $O(t^3)$, and
$\dlpnum(t)/t^3$ is bounded at $t=0$.

\subsection{Local expansion of surface integrals}
\label{sec:local-expansion}

Let $\bdy$ be a smooth closed surface.  For a target $\x$ near $\bdy$, let $\xstar$ be the closest point on
$\bdy$.  The signed distance of $\x$ from $\bdy$ is
$\zeta=(\x-\xstar)\cdot\nor[\xstar]$, which is positive on the side into
which the unit normal $\nor[\xstar]$ points.  Since $\x-\xstar$ is normal
to $\bdy$ at $\xstar$, we have $\x=\xstar+\zeta\nor[\xstar]$.  We measure this distance in units of
the cutoff,
\be
\label{eq:d-def}
  d=\frac{|\zeta|}{\dcut},
\ee
and call $d$ the \emph{scaled distance} from the target to the surface.
For $\x\in\bdy$, we have $\xstar=\x$ and $\zeta=d=0$.  In an orthonormal frame
$(\boldsymbol\tau_1,\boldsymbol\tau_2,\nor[\xstar])$, the surface near
$\xstar$ is a graph over its tangent plane,
\be
\label{eq:monge}
  \y(u,v)=\xstar+u\,\boldsymbol\tau_1+v\,\boldsymbol\tau_2
       +g(u,v)\,\nor[\xstar],
  \qquad g(0,0)=0,\ \nabla g(0,0)=\boldsymbol0,
\ee
where $(u,v)$ are Cartesian coordinates in the tangent plane.  In polar coordinates in the
$(u,v)$-plane, $r$ depends on both the radius and the angle.  We
therefore use the radial variable
\be
\label{eq:rho-def}
  \rho=\bigl(r^2-\zeta^2\bigr)^{1/2}
\ee
introduced in~\cite[Sec.~3]{beale2024extrapolated}.  Then
$r=(\rho^2+\zeta^2)^{1/2}$ depends on $\rho$ alone, and in the integral of a radial kernel over
$\bdy$ the geometry enters only through the area element.  On the surface, $\rho=r$.

\begin{lemma}[Local expansion]
\label{lem:local-expansion}
Let $f\in C^\infty(\bdy)$, $\Nexp\ge1$, and $r=|\x-\y|$.  For every
$\dcut>0$ below a constant that depends only on $\bdy$, and for every
target with $d<1$,
\be
\label{eq:local-expansion}
  \int_{r<\dcut}K\!\lp\frac{r}{\dcut}\rp f(\y)\,dS_{\y}
  =\sum_{j=0}^{\Nexp-1}\gamma_j\,\dcut^{2j+2}
   \int_d^1K(t)\,(t^2-d^2)^j\,t\,dt+R_{\Nexp},
\ee
\be
\label{eq:local-remainder}
  |R_{\Nexp}|\le C\,\dcut^{2\Nexp+2}
   \int_d^1|K(t)|\,(t^2-d^2)^{\Nexp}\,t\,dt,
\ee
for every function $K$ on $(d,1)$ for which the integrals on the right
converge absolutely.  The coefficients $\gamma_j$ depend on $f$,
$\bdy$, $\xstar$, and $\zeta$, but not on $\dcut$ or $K$.  They are bounded uniformly in $\xstar$ and $\zeta$ and continuous in
$\zeta$, and $\gamma_0=2\pi f(\xstar)$ for $\zeta=0$.  The constant $C$
and the bounds on the $\gamma_j$ depend only on $\bdy$, $\Nexp$, and
bounds on the derivatives of $f$ of order at most $2\Nexp$.  If $f(\y)=O(|\y-\xstar|^2)$,
then $\gamma_0=0$, the sum in \cref{eq:local-expansion} may start at
$j=1$, and the integral with $j=0$ need not converge.
\end{lemma}

\begin{proof}
Only even powers of $\dcut$ appear in \cref{eq:local-expansion} because
the odd powers of $\rho$ cancel in the angular integral, and this is
immediate when the integrand is a smooth function of Cartesian
coordinates whose polar radius is $\rho$.  We therefore change both
the radius and the angle of the polar coordinates in the
$(u,v)$-plane.  By Taylor's formula with integral remainder,
\[
  g(u,v)=\int_0^1(1-\tau)\,(u,v)\,\nabla^2g(\tau u,\tau v)\,
  (u,v)^{T}\,d\tau .
\]
By \cref{eq:monge}, $r^2=u^2+v^2+(g-\zeta)^2$, and \cref{eq:rho-def}
gives
\be
\label{eq:rho-quadratic}
\ba
  \rho^2&=u^2+v^2-(2\zeta-g)\,g=(u,v)\,\mathsf A\,(u,v)^{T},\\
  \mathsf A&=\mathsf I-(2\zeta-g)\int_0^1(1-\tau)\,
  \nabla^2g(\tau u,\tau v)\,d\tau .
\ea
\ee
The matrix $\mathsf A$ is symmetric and smooth in $(u,v)$, and equals
$\mathsf I-\zeta\nabla^2g(0,0)$ at $u=v=0$.  For $|\zeta|$ and $u^2+v^2$ below a constant that depends only on
$\bdy$, the matrix $\mathsf A$ is positive definite.  Let $\mathsf A^{1/2}$ be its positive definite square root.  The map
$(u,v)^{T}\mapsto\mathsf A^{1/2}(u,v)^{T}$ is a smooth change of variables
with a smooth inverse.  Since $|\mathsf A^{1/2}(u,v)^{T}|=\rho$ by
\cref{eq:rho-quadratic}, we define the angle $\theta$ by
\be
\label{eq:smooth-polar}
  \mathsf A^{1/2}(u,v)^{T}=\rho\,(\cos\theta,\sin\theta)^{T},
\ee
so that $\rho\cos\theta$ and $\rho\sin\theta$ are Cartesian coordinates
that are smooth functions of $(u,v)$, and $(u,v)$ are smooth functions of
them.

Let $\dcut$ be so small that the part of
$\bdy$ in the ball $r<\dcut$ lies in the graph \cref{eq:monge} and
corresponds to the disk $\rho<(\dcut^2-\zeta^2)^{1/2}$.  The area
element is $dS_{\y}=J\,du\,dv$ with $J=(1+|\nabla g|^2)^{1/2}$, so that
\be
\label{eq:weight}
  f(\y)\,dS_{\y}=\widetilde w\,\rho\,d\rho\,d\theta,
\ee
where $\widetilde w$ is the product of $f\circ\y$, $J$, and the
Jacobian determinant of $(u,v)$ with respect to
$(\rho\cos\theta,\rho\sin\theta)$.  Thus $\widetilde w$ is a smooth function of $\rho\cos\theta$ and
$\rho\sin\theta$.  Up to $O(\rho^{2\Nexp})$ uniformly in $\theta$, its
Taylor expansion about the origin is the sum of the terms
$\widetilde w_k(\theta)\rho^k$ with $k<2\Nexp$, where $\widetilde w_k$ is
a homogeneous polynomial of degree $k$ in $\cos\theta$ and $\sin\theta$.
For odd $k$, $\widetilde w_k(\theta+\pi)=-\widetilde w_k(\theta)$, and the
integral of $\widetilde w_k$ over $[0,2\pi]$ vanishes.  For $k=2j$, the
substitution $\rho^2+\zeta^2=\dcut^2t^2$ gives $\rho\,d\rho=\dcut^2t\,dt$
and $\rho^{2j}=\dcut^{2j}(t^2-d^2)^j$, and hence
\[
  \int_0^{(\dcut^2-\zeta^2)^{1/2}}
  K\!\lp\frac{(\rho^2+\zeta^2)^{1/2}}{\dcut}\rp\rho^{2j}\,\rho\,d\rho
  =\dcut^{2j+2}\int_d^1K(t)\,(t^2-d^2)^j\,t\,dt .
\]
This gives \cref{eq:local-expansion} with $\gamma_j$ equal to the integral
of $\widetilde w_{2j}$ over $[0,2\pi]$, and the same substitution bounds
the remainder by \cref{eq:local-remainder}.  For $\zeta=0$, we have $J=1$
and $\mathsf A=\mathsf I$ at the origin, so that $\widetilde w_0=f(\xstar)$
and $\gamma_0=2\pi f(\xstar)$.  If
$f(\y)=O(|\y-\xstar|^2)$, then $\widetilde w=O(\rho^2)$, so that $\widetilde w_0$ and
$\widetilde w_1$ vanish and the expansion starts at $j=1$.
\end{proof}

If the integrals of two kernels against $(t^2-d^2)^j\,t$ on $[d,1]$ agree
for $j<\Nexp$, the lemma applied to their difference shows that their
integrals against every smooth density on a smooth surface agree up to
the remainder \cref{eq:local-remainder}.

\section{Local regularized kernels with the prolate window}
\label{sec:method}

For a cutoff $\dcut$, the kernel split
\cref{eq:kernel-split,eq:dlp-split,eq:RD-def} divides the layer
potentials \cref{eq:intro-layer} into mollified potentials and residual potentials,
\be
\label{eq:residual-split}
\ba
  \Sop[\sig](\x)&=\MollS[\sig](\x)
   +\frac1{4\pi\dcut}\int_{\bdy}\Rslp\!\lp\frac{|\x-\y|}{\dcut}\rp
    \sig(\y)\,dS_{\y},\\
  \Dop[\mux](\x)&=\MollD[\mux](\x)
   +\frac1{4\pi\dcut^3}\int_{\bdy}\nor[\y]\cdot(\x-\y)\,
    \Rdlp\!\lp\frac{|\x-\y|}{\dcut}\rp\mux(\y)\,dS_{\y},
\ea
\ee
where the \emph{mollified potentials} are
\be
\label{eq:smooth-ops}
\ba
  \MollS[\sig](\x)
  &=\frac1{4\pi}\int_{\bdy}\frac{\antider(|\x-\y|/\dcut)}{|\x-\y|}\,
    \sig(\y)\,dS_{\y}, \\
  \MollD[\mux](\x)
  &=\frac1{4\pi}\int_{\bdy}\frac{\nor[\y]\cdot(\x-\y)}{|\x-\y|^3}\,
    \dlpnum(|\x-\y|/\dcut)\,\mux(\y)\,dS_{\y}.
\ea
\ee
The modified DMK of \cref{sec:transfer} evaluates the mollified
potentials.  The residual kernels are singular at $\y=\x$ and vanish
outside the ball $|\x-\y|<\dcut$.  By \cref{eq:kernel-split,eq:dlp-split}, the
residual of the double layer kernel is the source-normal derivative of
the residual of the single layer kernel.

We replace the residual kernels by \emph{local regularized kernels},
which are nonsingular kernels that are supported in the same ball and
have the same low-order moments as the residual kernels.  By
\cref{lem:local-expansion}, the error of this replacement is of high
order in $\dcut$.  This is the high-order regularization
of~\cite{beale2025high}, with the prolate window in place of the
Gaussian (\cref{sec:gaussian}) and without density subtraction for the
double layer potential near the surface (\cref{thm:dlp-near}).  The
regularized potentials are
\begin{align}
  \Sop_\dcut[\sig](\x)&=\MollS[\sig](\x)+\LocS[\sig](\x),
  \label{eq:Sreg-op}\\
  \Dop_\dcut[\mux](\x)&=\MollD[\mux](\x)+\LocD[\mux](\x),
  \label{eq:Dreg-op}
\end{align}
whose \emph{local parts} $\LocS[\sig]$ and $\LocD[\mux]$ are the
integrals over the ball of the local regularized kernels times the
densities.  In \cref{sec:on,sec:near}, we construct the local regularized
single layer kernel on and near the surface and obtain the local
regularized double layer kernel from it by differentiation.

\subsection{Local regularized kernels on the surface}
\label{sec:on}

If a radial kernel is smooth in $\x-\y$, it is a smooth function of
$s=t^2$, with $t$ as in \cref{eq:t-of-r}.  We therefore
seek the \emph{local regularized single layer kernel} as a function
$L_{\rm S}(s)$ that vanishes for $s\ge1$.  The local part of the
regularized single layer
potential is
\be
\label{eq:LocS}
  \LocS[\sig](\x)
  =\frac{1}{4\pi\dcut}\int_{|\x-\y|<\dcut}
   L_{\rm S}\!\lp\frac{|\x-\y|^2}{\dcut^2}\rp\sig(\y)\,dS_{\y}.
\ee
\begin{theorem}[Local regularized single layer kernel on the surface]
\label{thm:slp-on}
Let $\bdy$ and $\sig$ be smooth, let $\Jord\ge1$, and for $0\le s<1$
let
\be
\label{eq:CS}
  L_{\rm S}(s)=\win(\sqrt s)\,(1-s)\,\PS(s),
  \qquad
  \PS(s)=\sum_{\ell=0}^{\Jord-1}a_\ell\,\Lbasis_\ell(s),
\ee
with $L_{\rm S}(s)=0$ for $s\ge1$, where $\Lbasis_\ell(s)=P_\ell(2s-1)$ are
the shifted Legendre polynomials and
$\boldsymbol a=(a_0,\ldots,a_{\Jord-1})^T$ solves
\be
\label{eq:slp-system}
  \mathsf M\,\boldsymbol a=\boldsymbol\beta,
\ee
with
\[
  \mathsf M_{j\ell}=\int_0^1\win(\sqrt s)\,(1-s)\,
     \Lbasis_j(s)\Lbasis_\ell(s)\,ds,
  \qquad
  \beta_j=\int_0^1\Rslp(\sqrt s)\,\Lbasis_j(s)\,ds .
\]
Then $\mathsf M$ is symmetric positive definite, $L_{\rm S}$ reproduces the
low-order moments of the residual kernel,
\be
\label{eq:slp-moment}
  \int_0^1L_{\rm S}(t^2)\,t^{2j+1}\,dt=\int_0^1\Rslp(t)\,t^{2j+1}\,dt,
  \qquad j=0,1,\ldots,\Jord-1,
\ee
and there is a constant $C$, independent of $\x$ and $\dcut$, such that
for $\x\in\bdy$ and all sufficiently small $\dcut>0$,
\be
\label{eq:reg-rate}
  \bigl|\Sop_\dcut[\sig](\x)-\Sop[\sig](\x)\bigr|\le C\dcut^{\reg},
\ee
where $\reg=2\Jord+1$ is the \emph{regularization order}.
\end{theorem}

\begin{proof}
By \cref{eq:residual-split,eq:Sreg-op},
\be
\label{eq:Sp-surf}
\ba
  \Sop_\dcut[\sig](\x)-\Sop[\sig](\x)
  &=-\frac1{4\pi\dcut}\int_{|\x-\y|<\dcut}\frac{E_{\rm S}(t)}{t}\,
    \sig(\y)\,dS_{\y},\\
  E_{\rm S}(t)&=t\bigl[\Rslp(t)-L_{\rm S}(t^2)\bigr]
  =1-\antider(t)-t\,L_{\rm S}(t^2),
\ea
\ee
where $E_{\rm S}$ is bounded and vanishes for $t\ge1$.  \Cref{lem:local-expansion} with
$\zeta=0$ and with $E_{\rm S}(t)/t$ as the kernel $K$ gives
\be
\label{eq:slp-error-surf}
  \Sop_\dcut[\sig](\x)-\Sop[\sig](\x)
  =-\frac1{4\pi}\sum_{j=0}^{\Nexp-1}\gamma_j\,\dcut^{2j+1}
   \int_0^1E_{\rm S}(t)\,t^{2j}\,dt
  +O\bigl(\dcut^{2\Nexp+1}\bigr),
\ee
whose integrals vanish for $j<\Jord$ exactly when \cref{eq:slp-moment}
holds.  Equivalently, $\Rslp(t)-L_{\rm S}(t^2)$ is orthogonal on $[0,1]$
with the weight $t$ to the polynomials of degree less than $\Jord$ in
$s=t^2$.  Orthogonality to $\Lbasis_j(t^2)$, with \cref{eq:CS} and
$t\,dt=ds/2$, is the $j$th equation of \cref{eq:slp-system}.  Since $\win(\sqrt s)(1-s)>0$ for $0\le s<1$, the matrix $\mathsf M$ is a
Gram matrix with respect to a positive weight and is therefore positive
definite.  Thus
\cref{eq:slp-moment} holds, and the bound is \cref{eq:slp-error-surf}
with $\Nexp=\Jord$.
\end{proof}

The window makes $L_{\rm S}$ as smooth as the mollified kernel, and a
rule for smooth functions integrates the local part.  The factor $1-s$ makes $L_{\rm S}$ vanish at the cutoff, as $\Rslp$
does, and the integrand is therefore continuous across the sphere
$r=\dcut$.

Since $\nabla_{\y}s=-2(\x-\y)/\dcut^2$, differentiation in the source
normal turns the local part \cref{eq:LocS} of the single layer potential
into that of the double layer potential,
\be
\label{eq:dlp-final}
  \LocD[\mux](\x)=\frac1{4\pi}\int_{|\x-\y|<\dcut}
   \frac{\nor[\y]\cdot(\x-\y)}{\dcut^3}\,
      L_{\rm D}\!\lp\frac{|\x-\y|^2}{\dcut^2}\rp\mux(\y)\,dS_{\y},
\ee
where $L_{\rm D}=-2\,dL_{\rm S}/ds$.  On the surface, the double layer potential is the improper integral
$\Dop_{\rm pv}[\mux](\x)$~\cite{kress_2014}.  The split \cref{eq:residual-split} also holds for $\Dop_{\rm pv}$, which
$\Dop_\dcut$ approximates.

\begin{theorem}[Local regularized double layer kernel on the surface]
\label{thm:dlp-on}
Let $\bdy$ and $\mux$ be smooth, and let $L_{\rm S}$ be the local
regularized single layer kernel of \cref{thm:slp-on}.  For $0\le s<1$,
the local regularized double layer kernel is
\be
\label{eq:LD-def}
  L_{\rm D}(s)=-2\,\frac{dL_{\rm S}}{ds}(s)
  =-\frac{\win'(\sqrt s)}{\sqrt s}\,(1-s)\PS(s)
   -2\,\win(\sqrt s)\,\frac{d}{ds}\bigl[(1-s)\PS(s)\bigr],
\ee
and $L_{\rm D}(s)=0$ for $s\ge1$.  It reproduces the moments of the
residual kernel,
\be
\label{eq:LD-moment}
  \int_0^1L_{\rm D}(t^2)\,t^{2j+1}\,dt=\int_0^1\Rdlp(t)\,t^{2j+1}\,dt,
  \qquad j=1,\ldots,\Jord,
\ee
and there is a constant $C$, independent of $\x$ and $\dcut$, such that
for $\x\in\bdy$ and all sufficiently small $\dcut>0$,
\be
\label{eq:reg-rate-D}
  \bigl|\Dop_\dcut[\mux](\x)-\Dop_{\rm pv}[\mux](\x)\bigr|
  \le C\dcut^{\reg}.
\ee
\end{theorem}

\begin{proof}
By \cref{eq:Sp-surf,eq:RD-def}, we have
\be
\label{eq:RD-LD}
  t^3\bigl[\Rdlp(t)-L_{\rm D}(t^2)\bigr]=-t^2\,\partial_t\bigl(E_{\rm S}(t)/t\bigr).
\ee
Since $E_{\rm S}$ is bounded and $E_{\rm S}(1)=0$, integration by parts gives
\be
\label{eq:inherit-surf}
  \int_0^1\bigl[\Rdlp(t)-L_{\rm D}(t^2)\bigr]\,t^{2j+1}\,dt
  =2j\int_0^1E_{\rm S}(t)\,t^{2j-2}\,dt,\qquad j\ge1,
\ee
and the right side vanishes for $1\le j\le\Jord$ by \cref{eq:slp-moment},
which proves \cref{eq:LD-moment}.  The factor $\win'(\sqrt s)/\sqrt s$ in
\cref{eq:LD-def} is bounded because $\psi_0^c$ is even.  For $\y\in\bdy$,
the function \mbox{$V(\y)=\nor[\y]\cdot(\x-\y)$} is $O(|\y-\x|^2)$, and
\[
  \Dop_\dcut[\mux](\x)-\Dop_{\rm pv}[\mux](\x)
  =\frac1{4\pi\dcut^3}\int_{|\x-\y|<\dcut}
   \bigl[L_{\rm D}(t^2)-\Rdlp(t)\bigr]\,V(\y)\,\mux(\y)\,dS_{\y}.
\]
\Cref{lem:local-expansion} with $K(t)=L_{\rm D}(t^2)-\Rdlp(t)$, $f=V\mux$, and
$\Nexp=\Jord+1$ has no term with $j=0$ and, by \cref{eq:LD-moment}, none
with $1\le j\le\Jord$.  Its remainder is $O(\dcut^{2\Jord+4})$, which gives
$O(\dcut^{2\Jord+1})$ after division by $\dcut^3$.
\end{proof}

Since the factor $1-s$ makes $E_{\rm S}$ vanish at $t=1$, the
integration by parts in \cref{eq:inherit-surf} has no boundary term, and
$L_{\rm D}$ inherits the moment conditions exactly.
The kernel $L_{\rm D}$ still jumps at the cutoff, by its left limit
$L_{\rm D}(1^-)=2\win(1)\PS(1)$ (\cref{rem:flat-window}).

\begin{remark}[A window that vanishes at the cutoff]
\label{rem:flat-window}
The jump can be removed by replacing $\psi_0^c$ with the combination of
the prolate spheroidal wave functions of even order
$\psi_0^c,\psi_2^c,\ldots,\psi_{2K+4}^c$ closest to it in $L^2[-1,1]$
whose derivatives of orders $0,\ldots,K$ vanish at $t=1$.  On the sphere of \cref{sec:num-sphere}, windows with $K=0$ and $K=1$
change the errors of the single and double layer potentials by less than
a factor of two.  The hypersingular operator, however, would need such a
window, because the second derivatives of the mollified kernel
have a surface term on the sphere $|\x-\y|=\dcut$ proportional to
$\win(1)$ and jumps proportional to $\win'(1)\approx-c^2\win(1)/2$.
\end{remark}

\subsection{Local regularized kernels near the surface}
\label{sec:near}

For a target whose scaled distance \cref{eq:d-def} is $d<1$, the moments
of \cref{lem:local-expansion} are integrals over $d\le t\le1$ with the
weights $(t^2-d^2)^j$, whereas for $d\ge1$ the local parts vanish.  In
the variable
\be
\label{eq:local-vars}
  \xi=\frac{s-d^2}{1-d^2},
\ee
with $s=t^2$, the interval becomes $0\le\xi\le1$ and the weights become
$(1-d^2)^j\xi^j$.

We keep the window and the factor $1-s$ and write the polynomial in
$\xi$, with coefficients that depend on $d$.  The local part of the
regularized single layer potential becomes
\be
\label{eq:LocS-near}
  \LocS[\sig](\x)
  =\frac{1}{4\pi\dcut}\int_{|\x-\y|<\dcut}
   L_{\rm S}\!\lp\frac{|\x-\y|^2}{\dcut^2},d\rp\sig(\y)\,dS_{\y}.
\ee
\begin{theorem}[Local regularized single layer kernel near the surface]
\label{thm:slp-near}
Let $\bdy$ and $\sig$ be smooth, let $\Jord\ge1$ and $0<d_0<1$, and for
$0\le d<1$ and $0\le s<1$ let
\be
\label{eq:LS-family}
  L_{\rm S}(s,d)=\win(\sqrt s)\,(1-s)\,\PS(\xi,d),
  \qquad
  \PS(\xi,d)=\sum_{\ell=0}^{\Jord-1}a_\ell(d)\,\Lbasis_\ell(\xi),
\ee
with $L_{\rm S}(s,d)=0$ for $s\ge1$, where $\xi$ is given by
\cref{eq:local-vars} and $\boldsymbol a(d)$ solves
\be
\label{eq:offbdy-system}
  \mathsf M(d)\,\boldsymbol a(d)=\boldsymbol\beta(d),
\ee
with $t_d(\xi)=(d^2+(1-d^2)\xi)^{1/2}$ and
\[
  \mathsf M_{j\ell}(d)
    =\int_0^1 \win(t_d(\xi))\,\bigl(1-t_d(\xi)^2\bigr)\,
       \Lbasis_j(\xi)\Lbasis_\ell(\xi)\,d\xi,
  \qquad
  \beta_j(d)=\int_0^1 \Rslp(t_d(\xi))\,\Lbasis_j(\xi)\,d\xi .
\]
Then $\mathsf M(d)$ is symmetric positive definite, $\boldsymbol a(d)$ is
continuous on $[0,1)$, $L_{\rm S}(\cdot,d)$ reproduces the low-order
moments of the residual kernel,
\be
\label{eq:offbdy-moment}
  \int_d^1L_{\rm S}(t^2,d)\,(t^2-d^2)^j\,t\,dt
  =\int_d^1\Rslp(t)\,(t^2-d^2)^j\,t\,dt,
  \qquad j=0,\ldots,\Jord-1,
\ee
and there is a constant $C$, independent of $\x$ and $\dcut$, such that
for all sufficiently small $\dcut>0$ and every target with $d\le d_0$,
\be
\label{eq:near-reg-rate}
  |\Sop_\dcut[\sig](\x)-\Sop[\sig](\x)|\le C\dcut^{\reg}.
\ee
\end{theorem}

\begin{proof}
Let
\be
\label{eq:Sp}
  E_{\rm S}(t,d)=t\bigl[\Rslp(t)-L_{\rm S}(t^2,d)\bigr]
  =1-\antider(t)-t\,L_{\rm S}(t^2,d).
\ee
As in the proof of \cref{thm:slp-on}, \cref{lem:local-expansion} with
$K(t)=E_{\rm S}(t,d)/t$ gives
\be
\label{eq:slp-error-expansion}
  \Sop_\dcut[\sig](\x)-\Sop[\sig](\x)
  =-\frac1{4\pi}\sum_{j=0}^{\Nexp-1}\gamma_j\,\dcut^{2j+1}
   \int_d^1E_{\rm S}(t,d)\,(t^2-d^2)^j\,dt
  +O\bigl(\dcut^{2\Nexp+1}\bigr),
\ee
whose integrals vanish for $j<\Jord$ exactly when
\cref{eq:offbdy-moment} holds.  These conditions state that
$\Rslp(t)-L_{\rm S}(t^2,d)$ is orthogonal on $[d,1]$ with the weight $t$
to the polynomials of degree less than $\Jord$ in $\xi$, since
$(t^2-d^2)^j=(1-d^2)^j\xi^j$.  With \cref{eq:LS-family} and the
substitution $t=t_d(\xi)$, for which $t\,dt=(1-d^2)\,d\xi/2$, they become
\cref{eq:offbdy-system}.  The weight $\win(t_d(\xi))(1-t_d(\xi)^2)$ is positive for $0\le\xi<1$,
and $\mathsf M(d)$ is therefore positive definite.  Its entries are
continuous in $d$, and by dominated convergence with
$0\le\Rslp(t)\le1/t$, so are those of $\boldsymbol\beta(d)$.  Hence
$\boldsymbol a(d)$ is continuous and bounded for $d\le d_0$, and the bound is \cref{eq:slp-error-expansion}
with $\Nexp=\Jord$.
\end{proof}

For $d=0$, the kernel $L_{\rm S}(s,0)$ is that of \cref{thm:slp-on}.  With the polynomials written in $\xi$, \mbox{$\mathsf M(d)/(1-d^2)$} tends to a positive definite matrix as $d\to1$, and the condition number of $\mathsf M(d)$ stays bounded.

Near the surface, $L_{\rm S}$ also depends on $d$, which on a plane is
$|\nor\cdot(\x-\y)|/\dcut$.  The source-normal derivative of $L_{\rm S}$
therefore has a second term.  On a plane with unit normal $\nor$, the operator $\nor\cdot\nabla_{\y}$
equals $-\partial_\zeta$ on functions of $\x-\y$, where $\partial_\zeta$ is the
derivative in the signed distance of the target at a fixed tangential
position.  Since $\partial_\zeta s=2\zeta/\dcut^2$,
$\partial_\zeta d=\sgn(\zeta)/\dcut$, and $\nor\cdot(\x-\y)=\zeta$,
\[
  \nor\cdot\nabla_{\y}\left[\frac1{\dcut}L_{\rm S}(s,d)\right]
  =\frac{\nor\cdot(\x-\y)}{\dcut^3}\,L_{\rm D}(s,d)
   -\frac{\sgn(\zeta)}{\dcut^2}\,\partial_dL_{\rm S}(s,d),
\]
with $L_{\rm D}=-2\,\partial_sL_{\rm S}$.  With the exact factor
$\nor[\y]\cdot(\x-\y)$ and the signed distance $\zeta$ of the target,
we define the local part of the regularized double layer potential near
a curved surface by
\be
\label{eq:Dreg-explicit}
\begin{aligned}
 \LocD[\mux](\x)={}&\frac1{4\pi}\int_{|\x-\y|<\dcut}
   \frac{\nor[\y]\cdot(\x-\y)}{\dcut^3}\,L_{\rm D}(s,d)\,
   \mux(\y)\,dS_{\y}\\
 &-\frac{\sgn(\zeta)}{4\pi\dcut^2}\int_{|\x-\y|<\dcut}
   \partial_dL_{\rm S}(s,d)\,\mux(\y)\,dS_{\y},
\end{aligned}
\ee
where $s=|\x-\y|^2/\dcut^2$ and $\sgn(0)=0$.  The first integral is the
\emph{radial term}, with the local regularized double layer kernel
$L_{\rm D}(s,d)$, and reduces to \cref{eq:dlp-final} for $d=0$.  The
second is the \emph{height term}, which vanishes on the surface, has
opposite signs on the two sides, and produces the jump of the potential
(\cref{cor:jump}).

\begin{theorem}[Local regularized double layer kernel near the surface]
\label{thm:dlp-near}
Let $\bdy$ and $\mux$ be smooth, let $\Jord\ge1$ and $0<d_0<1$, and let
$L_{\rm S}(s,d)$ be the local regularized single layer kernel of
\cref{thm:slp-near}.  For $0\le s<1$, the local regularized double layer
kernel $L_{\rm D}=-2\,\partial_sL_{\rm S}$ is
\be
\label{eq:LD-offsurf}
 L_{\rm D}(s,d)=2\win(\sqrt s)\,\PS
   -\frac{\win'(\sqrt s)}{\sqrt s}\,(1-s)\,\PS
   -\frac{2\win(\sqrt s)\,(1-s)}{1-d^2}\,\partial_\xi\PS ,
\ee
with $\PS$ and $\partial_\xi\PS$ evaluated at $(\xi,d)$, and the kernel
of the height term in \cref{eq:Dreg-explicit} is
\be
\label{eq:height-deriv}
  \partial_dL_{\rm S}(s,d)
  =\win(\sqrt s)(1-s)\sum_{\ell=0}^{\Jord-1}b_\ell(d)\Lbasis_\ell(\xi),
\ee
where $\boldsymbol b(d)$ solves
\be
\label{eq:height-system}
  \sum_{\ell=0}^{\Jord-1}\mathsf M_{j\ell}(d)\,b_\ell(d)
  =-\frac{2(-1)^jE_{\rm S}(d,d)}{1-d^2},
  \qquad j=0,\ldots,\Jord-1,
\ee
with the matrix of \cref{eq:offbdy-system} and
$E_{\rm S}(d,d)=1-\antider(d)-d\,L_{\rm S}(d^2,d)$.  The kernel
$L_{\rm D}(\cdot,d)$ reproduces the moments of the residual kernel,
\[
  \int_d^1L_{\rm D}(t^2,d)\,f(\xi)\,t\,dt
  =\int_d^1\Rdlp(t)\,f(\xi)\,t\,dt,
\]
for every polynomial $f$ of degree at most $\Jord$ with $f(0)=0$, and
there is a constant $C$, independent of $\x$ and $\dcut$, such that for all
sufficiently small $\dcut>0$ and every target with $d\le d_0$,
\be
\label{eq:near-reg-rate-D}
  |\Dop_\dcut[\mux](\x)-\Dop[\mux](\x)|\le C\dcut^{2\Jord}.
\ee
\end{theorem}

\begin{proof}
Differentiating \cref{eq:LS-family} in $s$, with
$\partial_s\xi=1/(1-d^2)$, gives \cref{eq:LD-offsurf}.  Differentiating in
$d$, with $\partial_d\xi=-2d(1-\xi)/(1-d^2)$, shows that
$\partial_dL_{\rm S}$ has the form \cref{eq:height-deriv}.  Since
$\mathsf M(d)$ and $\boldsymbol\beta(d)$ are continuously differentiable
for $0<d<1$, so is $\boldsymbol a(d)$, and at $d=0$ we take the one-sided
derivative.  Rather than differentiating $\boldsymbol a(d)$, we differentiate in $d$
the integrals in \cref{eq:slp-error-expansion}, which vanish for all $d$
when $j<\Jord$.  Since $\partial_dE_{\rm S}=-t\,\partial_dL_{\rm S}$, the term from the
derivative of the weight vanishes for $j\ge1$ by the condition of index
$j-1$, and the lower limit contributes $-E_{\rm S}(d,d)$ for $j=0$.  Hence
\be
\label{eq:height-moment-endpoint}
  \int_d^1 t\,\partial_dL_{\rm S}(t^2,d)\,(t^2-d^2)^j\,dt
  =-E_{\rm S}(d,d)\,\delta_{j0},
  \qquad j=0,\ldots,\Jord-1,
\ee
where $\delta_{j0}$ is the Kronecker delta.
With \cref{eq:height-deriv}, the change of variable of the proof of
\cref{thm:slp-near}, and $\Lbasis_j(0)=(-1)^j$, these are
\cref{eq:height-system}.  As $d\to0^+$, we have $E_{\rm S}(d,d)\to1$, and $\boldsymbol b(d)$ stays
bounded.

For the moments, \cref{eq:RD-LD} holds also for $d>0$.  Since
$d\xi/dt=2t/(1-d^2)$ and $E_{\rm S}(1,d)=0$, integration by parts then
gives, for every polynomial $f$,
\be
\label{eq:dlp-ibp}
 d\int_d^1\bigl[\Rdlp(t)-L_{\rm D}(t^2,d)\bigr]f(\xi)\,t\,dt
 =E_{\rm S}(d,d)\,f(0)
  +\frac{2d}{1-d^2}\int_d^1E_{\rm S}(t,d)\,f'(\xi)\,dt .
\ee
For $f(0)=0$, division by $d$ gives
\be
\label{eq:inherit}
 \int_d^1\bigl[\Rdlp(t)-L_{\rm D}(t^2,d)\bigr]f(\xi)\,t\,dt
 =\frac{2}{1-d^2}\int_d^1E_{\rm S}(t,d)\,f'(\xi)\,dt ,
\ee
which holds also for $d=0$ and vanishes by \cref{eq:offbdy-moment} when
$f$ has degree at most $\Jord$.

For the bound, we write $\x=\xstar+\zeta\nor[\xstar]$, so that
\[
  \nor[\y]\cdot(\x-\y)=\zeta W(\y)+V(\y),\qquad
  W(\y)=\nor[\y]\cdot\nor[\xstar],\qquad V(\y)=\nor[\y]\cdot(\xstar-\y).
\]
Here $W(\xstar)=1$, and $W-1$ and $V$ are $O(|\y-\xstar|^2)$.  With \cref{eq:residual-split}, \cref{eq:Dreg-explicit}, and
$\zeta=\sgn(\zeta)\,\dcut d$,
the error splits into three terms,
\[
\ba
  \Dop_\dcut[\mux](\x)-\Dop[\mux](\x)
  ={}&\frac{\sgn(\zeta)}{4\pi\dcut^2}\int_{|\x-\y|<\dcut}
   \bigl\{d\,[L_{\rm D}-\Rdlp]-\partial_dL_{\rm S}\bigr\}\,
   \mux\,dS_{\y}\\
  &+\frac{\sgn(\zeta)\,d}{4\pi\dcut^2}\int_{|\x-\y|<\dcut}
   [L_{\rm D}-\Rdlp]\,(W-1)\,\mux\,dS_{\y}\\
  &+\frac1{4\pi\dcut^3}\int_{|\x-\y|<\dcut}
   [L_{\rm D}-\Rdlp]\,V\mux\,dS_{\y}.
\ea
\]
For $d=0$, the first two terms vanish, since $\sgn(0)=0$.  For $d>0$,
\cref{lem:local-expansion} with \mbox{$f=\mux$} and $\Nexp=\Jord$ expresses the
first term through the moments of \mbox{$d[L_{\rm D}-\Rdlp]-\partial_dL_{\rm S}$}
with the weights $(t^2-d^2)^jt$ on $[d,1]$, which vanish for $j<\Jord$ by
\cref{eq:offbdy-moment,eq:dlp-ibp,eq:height-moment-endpoint}.  Its remainder makes the term $O(\dcut^{2\Jord})$ uniformly in $d$, since
$t^3\Rdlp(t)$ is bounded and $t\ge d$.  The functions $(W-1)\mux$ and
$V\mux$ in the other two terms are $O(|\y-\xstar|^2)$, and
\cref{lem:local-expansion} with $\Nexp=\Jord+1$ and \cref{eq:inherit}
make these terms $O(\dcut^{2\Jord+2})$ and $O(\dcut^{2\Jord+1})$.
\end{proof}

Near the surface, the regularized double layer potential thus has order
$2\Jord$ rather than
$2\Jord+1$, since the first term has a nonzero moment with $j=\Jord$.
Increasing $\Jord$ by one for off surface targets restores the
on surface order.  The argument of the proof also gives the jump relation
of the double layer potential~\cite{kress_2014} up to $O(\dcut^{2\Jord})$,
with the sign $+$ on the side into which the normal points.

\begin{corollary}
\label{cor:jump}
Under the assumptions of \cref{thm:dlp-near}, for $\xstar\in\bdy$,
\[
  \lim_{\zeta\to0^\pm}\Dop_\dcut[\mux](\xstar+\zeta\nor[\xstar])
  =\Dop_{\rm pv}[\mux](\xstar)\pm\half\mux(\xstar)+O(\dcut^{2\Jord}).
\]
\end{corollary}

\begin{proof}
As $\zeta\to0^\pm$ at fixed $\dcut$, the mollified potential and the
radial term of \cref{eq:Dreg-explicit} tend to the on surface regularized potential \cref{eq:Dreg-op} with the local part
\cref{eq:dlp-final}, which differs from
$\Dop_{\rm pv}[\mux](\xstar)$ by $O(\dcut^{2\Jord+1})$ by
\cref{thm:dlp-on}.  For the height term, the moments \cref{eq:height-moment-endpoint} and
\cref{lem:local-expansion} with $K(t)=\partial_dL_{\rm S}(t^2,d)$,
$f=\mux$, and $\Nexp=\Jord$ give
\[
  -\frac{\sgn(\zeta)}{4\pi\dcut^2}\int_{|\x-\y|<\dcut}
  \partial_dL_{\rm S}(t^2,d)\,\mux(\y)\,dS_{\y}
  =\frac{\sgn(\zeta)}{4\pi}\,\gamma_0\,E_{\rm S}(d,d)
   +O(\dcut^{2\Jord}).
\]
As $\zeta\to0$, we have $d\to0$, $E_{\rm S}(d,d)\to E_{\rm S}(0,0)=1$, and
$\gamma_0\to2\pi\mux(\xstar)$.  The height term therefore tends to
$\pm\half\mux(\xstar)$ up to $O(\dcut^{2\Jord})$.
\end{proof}

As $d\to1$, \mbox{$\boldsymbol\beta(d)/(1-d^2)$} also tends to a finite
vector, and $E_{\rm S}(d,d)=O((1-d^2)^2)$.  Hence $\boldsymbol a(d)$ and
$\boldsymbol b(d)$ stay bounded for all $d<1$, and the constants in
\cref{thm:slp-near,thm:dlp-near} do not depend on $d_0$.

\begin{remark}[Gaussian window]
\label{sec:gaussian}
The regularization of~\cite[Sec.~2]{beale2025high} uses the Gaussian window, for which $\antider_G=\erf$ and the residual
kernel is $\erfc(t)/t$.  Since the Gaussian has no cutoff, its local
kernel is the Gaussian times a polynomial in $s$, without the factor
$1-s$.  With the integrals extended to $[d,\infty)$, the moment conditions of this
kernel are solved in closed form.
With the Gaussian window, our radial term is the correction term of the
regularized double layer kernel of~\cite{beale2025high}, which has no
height term.  For the prolate window, the integrals have no closed form, and we solve
the $\Jord\times\Jord$ systems
\cref{eq:slp-system,eq:offbdy-system,eq:height-system}, which depend only
on the window, $\Jord$, and $d$.
\end{remark}

\section{DMK-accelerated regularized quadrature}
\label{sec:algorithm}

We now discretize the regularized potentials \cref{eq:Sreg-op,eq:Dreg-op}
and evaluate them with DMK.  Following~\cite{greengard2021fast}, we
suppose that the surface $\bdy$ is
partitioned into $\Npat$ curved triangular patches with disjoint
interiors, $\bdy=\bigcup_{j=1}^{\Npat}\bdypatch_j$.  The $j$th patch is
parametrized by a smooth chart \mbox{$\bX^j\colon T_0\to\bdypatch_j$}, where
$T_0=\{(u,v)\in\bbR^2: u\ge0,\ v\ge0,\ u+v\le1\}$ is the standard right
simplex.  The charts are oriented so that
$\partial_u\bX^j\times\partial_v\bX^j$ points outward.

\subsection{Discretization}
\label{sec:refine}

On each patch, the chart and the densities are represented to order $p$
by their Koornwinder expansions~\cite{koornwinder_1975}, or equivalently
by their values at the $n_p=p(p+1)/2$ Vioreanu--Rokhlin (VR) nodes on
$T_0$~\cite{vioreanu_2014}.  The VR nodes and weights are designed for
both interpolation and quadrature, and the VR rule is exact for
polynomials of total degree up to at least $p$ (see~\cite{greengard2021fast}).  The total number of surface nodes is
$\Nbdy=n_p\Npat$.  The targets $\x_i$, $i=1,\ldots,N_t$, lie on or off the
surface.

Given the cutoff $\dcut$
of the local regularized kernels, we define $\eta$ by $\dcut=\eta h$, where the
mesh size $h$ is a representative patch diameter (\cref{sec:numerics}),
and we let $\dcut_0=2\dcut$ denote the next coarser scale in
\cref{eq:telescope}.  DRQ splits each regularized potential into three
parts by scale,
\be
\label{eq:three-parts}
  \Sop_\dcut=\SmS+\DiffS+\LocS,\qquad \Dop_\dcut=\SmD+\DiffD+\LocD,
\ee
where $\SmS$ and $\SmD$ are the mollified potentials \cref{eq:smooth-ops}
with $\dcut_0$ in place of $\dcut$, and $\LocS$ and $\LocD$ are the local
parts of \cref{sec:method}.  The middle parts are
\mbox{$\DiffS=\MollS-\SmS$} and \mbox{$\DiffD=\MollD-\SmD$}.  The kernel
of $\DiffS$, the difference kernel between the scales $\dcut_0$ and
$\dcut$, is smooth and vanishes for $r\ge\dcut_0$.

Each part is integrated by a rule of its own order, and the geometry and
the densities are oversampled to the nodes of each rule from their
Koornwinder expansions.  By construction, the kernel of $\SmS$ varies on
the scale $\dcut_0$, which is comparable to the patch size, so that a rule
of order $p_{\rm sm}\ge p$ suffices on every patch.  The difference kernel
varies on the finer scale $\dcut$ and requires a rule of higher order
$p_{\rm diff}>p_{\rm sm}$, but only on the patches that intersect the ball
of radius $\dcut_0$ about each target.  (Running DMK down to the scale
$\dcut$ instead would require the finer rule on every patch.)  The local
regularized kernels, while also smooth, are more complicated than the
mollified kernel at the same scale, and we integrate them by a rule of
still higher order $p_{\rm loc}$ on the patches that intersect the ball
of radius $\dcut$ about each target.  Up to order $21$, the rules are VR
rules.  Above it, we use a variant of the conical product
rule~\cite{stroud1971}, in which Gauss--Legendre rules on the unit square
are mapped to $T_0$ by the Duffy transformation~\cite{Duffy}.  The orders
for each requested accuracy are given in \cref{tab:parameters}.

\subsection{Coupling with DMK}
\label{sec:transfer}

On a quasi-uniform mesh, the kernel $\antider(r/\dcut_0)/r$ of $\SmS$ is
the sum of all terms of \cref{eq:telescope} except the last two.  DMK
therefore evaluates $\SmS$ and $\SmD$, with the nodes of the rule of order
$p_{\rm sm}$ as sources.

In its original form, DMK splits the kernel of each source down to the
size of the leaf box that contains it, and the leaf boxes are determined
by the number of points they contain.  We modify DMK in two ways.  First,
each source carries a cutoff, and its kernel is split down to this
cutoff.  Second, the direct interactions within DMK evaluate $\DiffS$
and $\DiffD$ using the quadrature rule of order $p_{\rm diff}$.
On a quasi-uniform mesh, every source is associated with the same cutoff
$\dcut_0$, and boxes that contain sources are refined uniformly
down to the size $\dcut_0$.  \Cref{alg:mdmk} lists the changes to the
steps of~\cite[Sec.~3.5]{jiang2025cpam}. Otherwise, everything proceeds
as in the original algorithm.

\begin{algorithm}
\caption{Modified DMK for the mollified potentials.}
\label{alg:mdmk}
\begin{algorithmic}[1]
\Require Sources $\y_k$, their charges, dipoles, and cutoffs; the
densities; targets, each with the cutoff of the local regularized kernels.
\Ensure The mollified potentials \cref{eq:smooth-ops} at the targets.
\State \textbf{Initialization:} Refine a box while it contains a source
whose cutoff is smaller than the box size.
(The target distribution itself does not affect refinement.)  Each
source then lies in a box of the size of its cutoff, its \emph{terminal
box}.
\State \textbf{Upward pass:} Form the proxy charges of each source on its terminal box.
\State \textbf{Downward pass:} At each level, form the outgoing plane-wave
expansions only from the sources whose terminal boxes are finer than that
level.  The kernel of each source is thus split down to its cutoff and no
further.
\State \textbf{Direct interactions:} Sum the difference kernels instead of
the residual kernels.
\State \textbf{Self-interaction corrections:} Unnecessary and omitted.
\end{algorithmic}
\end{algorithm}

\subsection{Extension to adaptive meshes}
\label{sec:adaptive}

On an adaptive mesh, the scheme above needs two changes.  First, the
cutoff of each patch must be proportional to its size, so that the rule
of order $p_{\rm sm}$ resolves its mollified kernel.  We restrict the
cutoffs to the values $\dcut_\ell=\dcut_0/2^\ell$, so that each cutoff is the box size at one level of the DMK tree.  Each patch
$\bdypatch_j$ thus has a level $\ell_j$, which is $0$ for the largest patches and increases
by one each time the patch size is halved.  In the modified DMK, the
sources on $\bdypatch_j$ carry the cutoff $\dcut_{\ell_j}$, and their
residual kernel is $R_{\ell_j}$, where
$R_\ell(r)=(1-\antider(r/\dcut_\ell))/r$.

Second, the residual kernels of the patches near a target $\x$ have
different cutoffs, and we must bring them to a single, consistent
cutoff before they
are regularized.  We call this step \emph{reconciliation}.  It is needed
because a local regularized kernel has the same low-order moments as the
residual kernel but not the same values (\cref{sec:method}).  The
integrals of the two kernels against the density over the whole ball
about $\x$ therefore agree to high order in the cutoff, whereas those
over a single patch do not.

\begin{figure}[t]
\centering
\includegraphics[width=.6\textwidth]{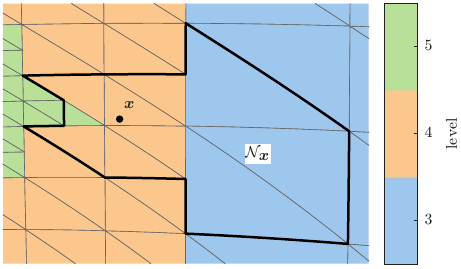}
\caption{An illustration of the \emph{reconciliation} procedure on a
2:1 balanced mesh.  The patches about a target $\x$ on the warped torus of
\cref{sec:num-warped} are seen along the normal at $\x$ and colored by
level.  The thick line is the boundary of $\mathcal N_{\x}$, the
patches whose distance from $\x$ is less than half their cutoff.  The
finest level in $\mathcal N_{\x}$ is $\ell=5$, and the residual kernels
of its patches are brought to the cutoff $\dcut_6$ of the local
regularized kernels.  For this, its patches at levels $3$ and $4$
are subdivided.}
\label{fig:balance}
\end{figure}

The residual kernel of a patch does not
vanish at $\x$ if the distance from $\x$ to the patch is less than its
cutoff.  If this distance is at least half the cutoff, however, the
effect of the residual kernel at $\x$ is the same as the
difference kernel of the patch itself
between the cutoffs $\dcut_{\ell_j}$ and $\dcut_{\ell_j+1}$, and we
integrate it on the patch as we do for the quasi-uniform case.
The patches that
require reconciliation are therefore those in
\be
\label{eq:Nx}
  \mathcal N_{\x}=\bigl\{\bdypatch_j:\
  \operatorname{dist}(\x,\bdypatch_j)<\dcut_{\ell_j+1}\bigr\}.
\ee
Since each patch carries its own cutoff, a coarse patch belongs to
$\mathcal N_{\x}$ at a larger distance from $\x$ than a fine one
(\cref{fig:balance}).  Let $\ell$ be the finest level
in $\mathcal N_{\x}$.  As on a quasi-uniform mesh, the residual
kernels at $\x$ must be brought to half the finest cutoff
present in $\mathcal N_{\x}$, namely $\dcut_{\ell+1}$.  On each
patch $\bdypatch_j$, we add the difference between the mollified kernels
with the
cutoffs $\dcut_{\ell+1}$ and $\dcut_{\ell_j}$, which is
$R_{\ell_j}-R_{\ell+1}$.  The modified DMK and these differences give
\be
\label{eq:adaptive-parts}
\ba
  \SmS[\sig](\x)&=\frac1{4\pi}\sum_{j=1}^{\Npat}\int_{\bdypatch_j}
  \frac{\antider(|\x-\y|/\dcut_{\ell_j})}{|\x-\y|}\,\sig(\y)\,dS_{\y},\\
  \DiffS[\sig](\x)&=\frac1{4\pi}\sum_{j=1}^{\Npat}\int_{\bdypatch_j}
  \bigl(R_{\ell_j}-R_{\ell+1}\bigr)(|\x-\y|)\,\sig(\y)\,dS_{\y}.
\ea
\ee
The integrand of $\DiffS$ is smooth and vanishes outside the ball of
radius $\max(\dcut_{\ell_j},\dcut_{\ell+1})$ about $\x$.  Since the
mollified and residual kernels with the same cutoff sum to $1/r$, the sum
$\SmS+\DiffS$ is the mollified potential
\cref{eq:smooth-ops} with the cutoff $\dcut_{\ell+1}$.  Thus
\cref{eq:three-parts} holds at $\x$ with $\dcut=\dcut_{\ell+1}$, and the
regularization errors are given by
\cref{thm:slp-on,thm:dlp-on,thm:slp-near,thm:dlp-near}.  The double layer
potential is treated in the same way.

For a patch of $\mathcal N_{\x}$ at level $\ell$, the difference
$R_\ell-R_{\ell+1}$ is the difference kernel of the quasi-uniform case,
and we compute its influence by smooth quadrature.  For a coarser patch
of $\mathcal N_{\x}$, at level $\ell_j<\ell$, the difference
$R_{\ell_j}-R_{\ell+1}$ is the sum of the difference kernels
$R_k-R_{k+1}$, $k=\ell_j,\ldots,\ell$.  The first is the difference
kernel of the patch itself, and we integrate it on the patch.  The others
are more sharply peaked, and in order to integrate $R_k-R_{k+1}$
accurately, we subdivide the patch into four children $k-\ell_j$ times.
Since this kernel vanishes outside the ball of radius $\dcut_k$ about
$\x$, only the descendants that meet this ball are needed.  The local
regularized kernels are integrated in the same way, on the descendants at
level $\ell$ that meet the ball of radius $\dcut_{\ell+1}$.

There is one final adjustment.  A patch finer than $\ell$ may intersect
the ball of radius $\dcut_{\ell+1}$ about $\x$.  For such a patch,
\cref{eq:adaptive-parts} calls for $R_{\ell_j}-R_{\ell+1}$, which is zero
at level $\ell+1$ and otherwise a sum of difference kernels smoother than
its own.  Its own difference kernel is therefore left out of the direct
interactions at $\x$, and we integrate $R_{\ell_j}-R_{\ell+1}$ on it with
the local regularized kernels.

The number of subdivisions depends on how rapidly the patch size varies,
and we bound it by assuming that the mesh is 2:1
balanced~\cite{bern1994provably}, in the sense that patches that touch
differ by at most one level.  A patch at level $\ell-1$ is subdivided at
most once.  For a patch $\bdypatch_j$ at level $\ell_j\le\ell-2$, the
patches that touch it are at most one level finer, and they cover a
neighborhood of $\bdypatch_j$ of width $c\,\dcut_{\ell_j}$, where $c>0$
depends only on the shapes of the patches.  The patches of
$\mathcal N_{\x}$ at level $\ell$ lie outside this neighborhood, and $\x$
lies within the distance $\dcut_{\ell+1}$ of them.  Hence the distance
from $\x$ to $\bdypatch_j$ is at least $c\,\dcut_{\ell_j}-\dcut_{\ell+1}$.  The
term $R_k-R_{k+1}$ vanishes on $\bdypatch_j$ once $\dcut_k$ is less than
this distance.  Since $k\le\ell$, we have $\dcut_{\ell+1}\le\dcut_k/2$,
and the term therefore vanishes once $\dcut_k<2c\,\dcut_{\ell_j}/3$.
The number $k-\ell_j$ of subdivisions is thus at most $\log_2(3/(2c))$,
independently of the number of levels.  In the examples of \cref{sec:num-warped}, a single
subdivision suffices on every base mesh except the coarsest, where two
are needed at a few targets.

\subsection{Algorithm and complexity}
\label{sec:complexity}

We summarize DRQ and the cost of each step in \cref{alg:main}.  So long
as the cutoff of each patch is commensurate with its size and the mesh is
2:1 balanced, the total cost is $O(\Nbdy+N_t)$.  As in essentially
all hierarchical fast algorithms, optimal performance is achieved when the
far field work and the local work are comparable.

\begin{algorithm}[t]
\caption{DMK-accelerated regularized quadrature.}
\label{alg:main}
\begin{algorithmic}[1]
\Require Patches $\bdypatch_j$ of order $p$ that form a 2:1 balanced
mesh, and their levels $\ell_j$ ($\ell_j=0$ on a quasi-uniform mesh);
densities $\sig$ and $\mux$ at the $\Nbdy$ surface nodes; targets $\x_i$,
$i=1,\ldots,N_t$; the requested accuracy $\eps$.
\Ensure The potentials $\Sop[\sig](\x_i)$ and $\Dop[\mux](\x_i)$,
$i=1,\ldots,N_t$, with $\Dop_{\rm pv}$ in place of $\Dop$ at the surface
nodes.
\State \textbf{Precomputation step:} Choose $c$, $\reg$, $\eta$,
$p_{\rm sm}$, $p_{\rm diff}$, and $p_{\rm loc}$ from
\cref{tab:parameters}.  Solve \cref{eq:slp-system}, and tabulate
$L_{\rm S}$, $L_{\rm D}$, the difference kernel, and the entries of
\cref{eq:offbdy-system,eq:height-system}.
[\emph{Cost $O(1)$.}]
\State On every patch, oversample the geometry and the densities to the
nodes of the rules of orders $p_{\rm sm}$, $p_{\rm diff}$, and
$p_{\rm loc}$.
[\emph{Cost $O(\Nbdy)$.}]
\State For each target $\x$, find the set $\mathcal N_{\x}$, its finest
level $\ell$, and the patches of level $\ell+1$ or finer that intersect
the ball of radius
$\dcut_{\ell+1}$ about $\x$.  Off the surface, find the closest point of $\x$
and its scaled distance $d$ on each surface component within the distance
$\dcut_{\ell+1}$ of $\x$.
[\emph{Cost $O(\Nbdy+N_t)$.}]
\State Evaluate the mollified potentials by the modified DMK
(\mbox{\cref{alg:mdmk}}), with the nodes of order $p_{\rm sm}$ as sources
and those of order $p_{\rm diff}$ for the difference kernels, which on the
coarser patches of $\mathcal N_{\x}$ are integrated on descendants.
[\emph{Cost \mbox{$O(\Nbdy+N_t)$}.}]
\State For each target and each surface component with $d<1$, solve
\cref{eq:offbdy-system,eq:height-system}, and add the local parts by the
rule of order $p_{\rm loc}$, on descendants as in Step~4, together with
$R_{\ell_j}-R_{\ell+1}$ on the patches of level $\ell+1$ or finer.
[\emph{Cost $O(N_t)$.}]
\end{algorithmic}
\end{algorithm}

Since each patch has its own cutoff, Step~3 searches from the patches.  The targets are sorted into boxes, and each patch
collects the targets within half its cutoff from nearby boxes.  A second
such search, with the radius $\dcut_{\ell+1}$, finds the patches at level
$\ell+1$ or finer.  The search thus costs $O(\Nbdy+N_t)$.  Off the
surface, the local parts \cref{eq:LocS-near,eq:Dreg-explicit} depend on
the scaled distance $d$ from the target to each surface component within
the cutoff.  Newton's method finds the closest point, and thus $d$.  (We
assume that the cutoff is small enough for it to be unique.)  The
$\Jord\times\Jord$ systems \cref{eq:offbdy-system,eq:height-system} are
formed from the tables of Step~1 and solved in $O(\Jord^3)$ operations
per target.

Finally, in an iterative solver, the direct sums of Steps~4 and~5 can be
stored as two sparse matrices with
$O(\Nbdy)$ entries, and each iteration then consists largely of one DMK
evaluation and two sparse matrix-vector products (\cref{sec:num-pins}).

\subsection{Parameter selection}
\label{sec:error}
\label{sec:quad-error}

The requested accuracy $\eps$ fixes the bandlimit $c$ of the window (\cref{sec:prolate})
and thus the accuracy of DMK.  We choose the order $p$ empirically,
roughly equal to the number of requested digits, since with a much lower
order the requested accuracy may be out of reach on meshes of practical
size.  The cutoff $\dcut=\eta h$ and the regularization order $\reg$ set
the regularization error
(\cref{thm:slp-on,thm:dlp-on,thm:slp-near,thm:dlp-near}), and the orders
$p_{\rm sm}$, $p_{\rm diff}$, and $p_{\rm loc}$ of the three rules set the
quadrature errors.  For each pair of $\eps$ and $p$, as
in~\cite[Sec.~5.3]{jiang2026cpam}, we obtained the remaining parameters
through extensive numerical experimentation on the stellarator and the
interlocking tori of \cref{sec:num-efficiency}.  We summarize our findings
in \cref{tab:parameters}.

\begin{table}[t]
\centering
\caption{Suggested parameters for the requested accuracy $\eps$ and the
order $p$.  The bandlimit is $c$, the regularization order is $\reg$, the
cutoff is $\dcut=\eta h$, and $p_{\rm sm}$, $p_{\rm diff}$, and
$p_{\rm loc}$ are the orders of the rules for the three parts
(\cref{sec:refine}).}
\label{tab:parameters}
\setlength{\tabcolsep}{5pt}
{\small
\begin{tabular}{rrrrrrrr}
\toprule
$\eps$ & $p$ & $c$ & $\reg$ & $\eta$ & $p_{\rm sm}$ & $p_{\rm diff}$ & $p_{\rm loc}$ \\
\midrule
$10^{-4}$ & $4$ & $12.0$ & $7$ & $0.4$ & $4$ & $8$ & $14$ \\
$10^{-6}$ & $6$ & $16.9$ & $11$ & $0.4$ & $8$ & $14$ & $22$ \\
$10^{-8}$ & $8$ & $21.7$ & $11$ & $0.4$ & $12$ & $18$ & $24$ \\
$10^{-9}$ & $10$ & $24.1$ & $13$ & $0.4$ & $14$ & $22$ & $33$ \\
$10^{-10}$ & $12$ & $26.4$ & $13$ & $0.4$ & $16$ & $22$ & $41$ \\
$10^{-12}$ & $14$ & $31.2$ & $13$ & $0.4$ & $18$ & $24$ & $42$ \\
\bottomrule
\end{tabular}
}
\end{table}

\section{Numerical results}
\label{sec:numerics}

In this section, we illustrate the accuracy and the efficiency of DRQ
on the geometries, meshes, and target grids
of~\cite[Sec.~5]{jiang2026cpam} and on two adaptive meshes.  The code
\texttt{DRQ}~\cite{DRQcode}, written in Fortran and C++, builds on the
open-source DMK code~\cite{DMKcode} and was compiled with GCC 13.3.0.
All timings are single-threaded and were measured on an Intel Core
Ultra~7 255H processor at $5.1$~GHz.  The mesh size $h$ of a
quasi-uniform mesh is the average over the patches of twice the largest
distance from a vertex of a patch to the centroid of its vertices.  Except in
\cref{sec:num-gaussian}, the parameters are those of
\cref{tab:parameters}.  In every test except that of \cref{tab:window}, the exact potentials
satisfy an identity such as Green's identity.  We compute the residual of
this identity with the regularized potentials at the targets $\x_i$ and
report it relative to a reference function $g$,
\be
\label{eq:num-error}
 E_\infty=\frac{\max_i|e(\x_i)|}{\max|g|},
\ee
where $e$ is the difference of the two sides of the identity and the
maximum of $|g|$ is taken over the targets unless stated otherwise.
Each test states its identity and $g$.

\begin{figure}[t]
\centering
\includegraphics[trim=84 88 72 73,clip,width=.45\textwidth]{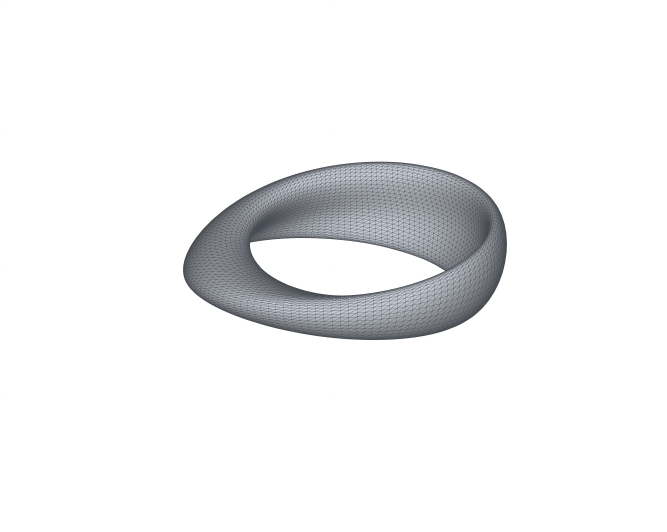}
\caption{Triangulated stellarator-shaped geometry.}
\label{fig:stellarator-geometry}
\end{figure}

\begin{table}[t]
\centering
\caption{The smallest correction radius in units of $h$ at which the
quadrature error of the mollified potentials on the stellarator (mesh
$\ell=2$, $p=4$) falls to $\eps$ for the rule of order $p_{\rm sm}$.  The
area ratio is the square of the ratio of the two radii.  The quadrature
error is the change in $\Sop[\partial_\nu u]-\Dop_{\rm pv}[u]$ at the
nodes relative to $\max|\partial_\nu u|$ when the rule of order
$p_{\rm sm}$ is replaced by one of order $p_{\rm sm}+8$.}
\label{tab:window}
\setlength{\tabcolsep}{4pt}
{\small
\begin{tabular}{rrrrr}
\toprule
& & \multicolumn{2}{c}{radius$/h$} & \\
\cmidrule(lr){3-4}
$\eps$ & $p_{\rm sm}$ & prolate & Gaussian & area ratio \\
\midrule
$10^{-4}$ & $4$ & $0.80$ & $1.42$ & $3.1$ \\
$10^{-6}$ & $8$ & $0.85$ & $1.52$ & $3.2$ \\
$10^{-8}$ & $12$ & $0.94$ & $1.60$ & $2.9$ \\
\bottomrule
\end{tabular}
}
\end{table}

\subsection{Comparison with the Gaussian window}
\label{sec:num-gaussian}

The window sets the \emph{correction radius}, the cutoff $\dcut_0$ at which
DMK stops.  The difference kernel and the local regularized kernels are summed
directly in the ball of this radius about each target.  For fixed $\eps$,
$p$, $p_{\rm diff}$, and $p_{\rm loc}$, the cost is proportional to the
area of the surface inside the ball.  The radius is limited from below
by the rule for the sources of DMK, which must resolve the mollified
kernel.  The smallest admissible radius is therefore proportional to the product of the radius of the
support of the residual kernel and the largest wavenumber of the mollified
kernel, a dimensionless number that equals $c$ for the prolate window.
For the Gaussian window
(\cref{sec:gaussian}), the residual $\erfc(r/\dcut)/r$ falls below $\eps$
only for $r\gtrsim\dcut\sqrt{\log(1/\eps)}$, and the mollified kernel
needs wavenumbers up to $2\sqrt{\log(1/\eps)}/\dcut$.  The product is
then about $2\log(1/\eps)$, which is $1.5$ to $1.8$ times $c$ for
$10^{-12}\le\eps\le10^{-4}$.

We measure the two correction radii on the stellarator
of~\cite[Sec.~5.3]{jiang2026cpam} (\cref{fig:stellarator-geometry}).
The boundary is given by
\[
\mathbf r(u,v) = \sum_{i=-1}^2 \sum_{j=-1}^1 \lambda_{i,j}
\begin{pmatrix}
\cos v \cos ( (1-i)u+jv) \\
\sin v \cos ( (1-i)u+jv) \\
\sin ( (1-i)u+jv)
\end{pmatrix} , \quad
(u,v) \in [0,2\pi]^2,
\]
where the nonzero coefficients are $\lambda_{-1,-1}=0.17$, $\lambda_{-1,0}=0.11$,
$\lambda_{0,0}=1$, $\lambda_{1,0}=4.5$, $\lambda_{2,0}=-0.25$, $\lambda_{0,1}=0.07$, and
$\lambda_{2,1}=-0.45$.
The mesh $\ell$, for $\ell=1,\ldots,5$, divides $[0,2\pi]^2$ into
$12\ell\times36\ell$ rectangles. A rectangle whose mapped edges differ in
length by more than a factor of $1.65$ is bisected in the longer
direction, and each rectangle is split into two triangles. We use the harmonic function $u(x,y,z)=e^{x/2}\cos(y/2)$, for which the
interior Green's identity $\half u=\Sop[\partial_\nu u]-\Dop_{\rm pv}[u]$
holds at the surface nodes, with $g=\partial_\nu u$.  With $\ell=2$ and
$p=4$, \cref{tab:window} shows that the Gaussian radius is $1.7$ to $1.8$
times the prolate one, as expected.

\subsection{Accuracy and convergence}
\label{sec:num-accuracy}
\label{sec:num-sphere}

\begin{figure}[t]
\centering
\includegraphics[width=.9\textwidth]{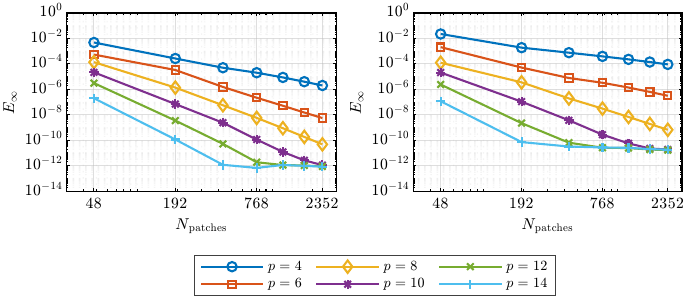}
\caption{On surface evaluation on the unit sphere: the error
$E_\infty$ at the surface nodes
for the single layer potential (left) and the double layer potential
(right), against the number of patches, for $p=4,6,\ldots,14$ and the
parameters of \cref{tab:parameters} for $\eps=10^{-12}$.}
\label{fig:sphere-convergence}
\end{figure}

\begin{table}[t]
\centering
\caption{Off surface evaluation on the unit sphere: the error
$E_\infty$ of Green's representation formula at the points of the
$102^3$ grid outside the sphere, including points near the surface,
relative to $\max|u|$ at the surface nodes.  The number of patches is
$\Npat=12n^2$, and the order is $p$.}
\label{tab:sphere-errors}
\setlength{\tabcolsep}{3pt}
{\small
\begin{tabular}{rrrrrrr}
\toprule
$\Npat$ & $p=4$ & $p=6$ & $p=8$ & $p=10$ & $p=12$ & $p=14$ \\
\midrule
$12\mathbin{\times}2^2$ & $1.4\times10^{0}$ & $2.1\times10^{-2}$ & $7.3\times10^{-3}$ & $7.1\times10^{-4}$ & $7.2\times10^{-5}$ & $6.0\times10^{-6}$ \\
$12\mathbin{\times}4^2$ & $3.4\times10^{-2}$ & $2.0\times10^{-3}$ & $1.2\times10^{-4}$ & $3.5\times10^{-6}$ & $1.4\times10^{-7}$ & $6.6\times10^{-9}$ \\
$12\mathbin{\times}6^2$ & $6.2\times10^{-3}$ & $2.1\times10^{-4}$ & $9.3\times10^{-6}$ & $1.5\times10^{-7}$ & $2.8\times10^{-9}$ & $7.2\times10^{-11}$ \\
$12\mathbin{\times}8^2$ & $3.2\times10^{-3}$ & $3.0\times10^{-5}$ & $6.1\times10^{-7}$ & $4.1\times10^{-9}$ & $1.2\times10^{-10}$ & $5.3\times10^{-11}$ \\
$12\mathbin{\times}10^2$ & $8.7\times10^{-4}$ & $8.8\times10^{-6}$ & $7.8\times10^{-8}$ & $6.0\times10^{-10}$ & $2.6\times10^{-11}$ & $2.6\times10^{-11}$ \\
$12\mathbin{\times}12^2$ & $4.9\times10^{-4}$ & $4.9\times10^{-6}$ & $2.5\times10^{-8}$ & $1.0\times10^{-10}$ & $1.7\times10^{-11}$ & $1.7\times10^{-11}$ \\
$12\mathbin{\times}14^2$ & $3.4\times10^{-4}$ & $2.6\times10^{-6}$ & $8.0\times10^{-9}$ & $5.1\times10^{-11}$ & $3.8\times10^{-11}$ & $3.8\times10^{-11}$ \\
\bottomrule
\end{tabular}
}
\end{table}

It is convenient to first study accuracy on the unit sphere, where layer potentials of
spherical harmonics are known in closed form.  As
in~\cite[Sec.~5.2]{jiang2026cpam}, the sphere is divided using the
cubed-sphere construction into
$\Npat=12n^2$ curved triangles with $n=2,4,\ldots,14$.
The surface and the density are represented to order $p$.  We use the
parameters in the row $\eps=10^{-12}$ of \cref{tab:parameters} for every
$p$.  The density is the harmonic polynomial
\be
\label{eq:num-sphere-u}
 u(x,y,z)=0.70\,\Re[(x+\mathrm i y)^8]+z\,\Im[(x+\mathrm i y)^7],
\ee
a spherical harmonic of degree $8$ on the sphere.  On the surface, the
identities are $\Sop[u]=u/17$ and $\Dop_{\rm pv}[u]=-u/34$ at the nodes,
with $g=u$.

\Cref{fig:sphere-convergence} shows the errors on the surface as a function of
the number of patches.  For $p\le10$, the observed order is close to $p$
for the single layer potential and approaches $p-1$ for the
double layer potential, whose kernel involves the normal.

Off the surface, we measure the error in Green's representation formula
at the points of the uniform $102^3$ grid on $[-1.5,1.5]^3$ outside the
sphere, relative to $\max|u|$ at the surface nodes, as
in~\cite[Table~1]{jiang2026cpam}.
\Cref{tab:sphere-errors} lists the errors, which decrease at an order
between $p-1$ and $p$ for $p\le10$ and $4\le n\le8$.  They are comparable to those of~\cite{jiang2026cpam}
for $p\le10$, but for $p=12,14$ they level off at a few times
$10^{-11}$ instead of a few times $10^{-13}$.

\subsection{Efficiency}
\label{sec:num-efficiency}

For a layer potential $A\in\{\Sop,\Dop\}$, we measure the cost of
the two parts of the evaluation: the \emph{local part}, which computes
$A^{\rm loc}$, and the \emph{mollified part}, which computes
$A^{\rm moll}$.  The local part includes the search for the patches near each target and
the integrals with the local regularized kernels.  Off the surface, it
also includes finding the closest points and solving
\cref{eq:offbdy-system,eq:height-system} for the coefficients of these
kernels.  The mollified part includes oversampling the density to the
sources of DMK, one DMK evaluation, and the evaluation of the difference
kernels.  As in~\mbox{\cite[Sec.~5.3]{jiang2026cpam}},
we report the throughputs $X^A_{\rm loc}$, $X^A_{\rm moll}$, and $X^A$ of the
local part, the mollified part, and the whole evaluation in targets per
second on one core.  The subscript $\bdy$ denotes the $\Nbdy$ surface
nodes, and the subscript $\mathcal T$ a set $\mathcal T$ of $N_t$ targets
off the surface.
Off the surface, $X^A_{{\rm loc},\mathcal T}$ counts only the
$N_t^{\rm loc}$ targets within $\dcut$ of the surface, since the local
parts vanish at more distant targets.

\subsubsection{Evaluation on the surface: a stellarator}
\label{sec:num-stellarator}

\begin{figure}[t]
\centering
\includegraphics[width=.9\textwidth]{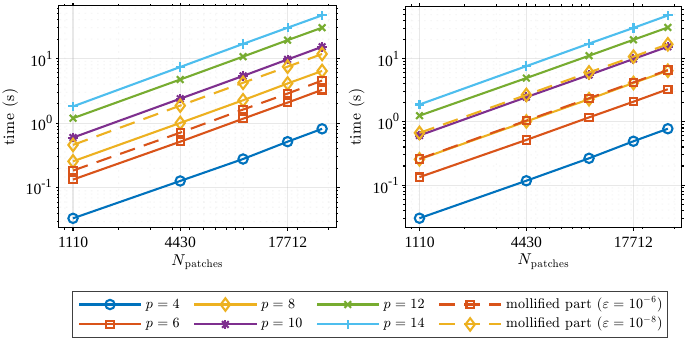}
\caption{On surface evaluation on the stellarator: times of the local parts for $p=4,6,\ldots,14$ against the number of
patches.  Left:
single layer potential.  Right: double layer potential.  The dashed curves show the mollified parts for $p=6$ with
$\eps=10^{-6}$ and for $p=8$ with $\eps=10^{-8}$.}
\label{fig:stellarator-timing}
\end{figure}

\begin{table}[t]
\centering
\caption{On surface evaluation on the stellarator on the meshes
$\ell=2,2,3,3,4,5$ for $p=4,6,\ldots,14$.  The throughputs are in surface nodes per second, and $E_\infty$ is the
error of the interior Green's identity.}
\label{tab:stellarator-throughput}
\setlength{\tabcolsep}{2.5pt}
{\footnotesize
\begin{tabular}{rrrrrrrrr}
\toprule
$p$ & $\Nbdy$ & $X_{{\rm loc},\bdy}^{\Sop}$ & $X_{{\rm moll},\bdy}^{\Sop}$
& $X_{{\rm loc},\bdy}^{\Dop}$ & $X_{{\rm moll},\bdy}^{\Dop}$
& $X_\bdy^{\Sop}$ & $X_\bdy^{\Dop}$ & $E_\infty$ \\
\midrule
$4$ & $44280$ & $3.47\times10^{5}$ & $2.81\times10^{5}$ & $3.79\times10^{5}$ & $2.00\times10^{5}$ & $1.55\times10^{5}$ & $1.31\times10^{5}$ & $3.2\times10^{-4}$ \\
$6$ & $93030$ & $1.80\times10^{5}$ & $1.31\times10^{5}$ & $1.80\times10^{5}$ & $8.89\times10^{4}$ & $7.56\times10^{4}$ & $5.94\times10^{4}$ & $6.7\times10^{-6}$ \\
$8$ & $358776$ & $1.59\times10^{5}$ & $8.52\times10^{4}$ & $1.57\times10^{5}$ & $5.92\times10^{4}$ & $5.54\times10^{4}$ & $4.30\times10^{4}$ & $2.3\times10^{-7}$ \\
$10$ & $548130$ & $1.02\times10^{5}$ & $5.35\times10^{4}$ & $9.92\times10^{4}$ & $3.89\times10^{4}$ & $3.51\times10^{4}$ & $2.80\times10^{4}$ & $2.0\times10^{-8}$ \\
$12$ & $1381536$ & $7.20\times10^{4}$ & $4.99\times10^{4}$ & $6.93\times10^{4}$ & $3.71\times10^{4}$ & $2.95\times10^{4}$ & $2.41\times10^{4}$ & $8.0\times10^{-10}$ \\
$14$ & $2902830$ & $6.25\times10^{4}$ & $3.02\times10^{4}$ & $6.00\times10^{4}$ & $2.17\times10^{4}$ & $2.04\times10^{4}$ & $1.59\times10^{4}$ & $3.6\times10^{-11}$ \\
\bottomrule
\end{tabular}
}

\end{table}

\begin{table}[t]
\centering
\caption{The local parts of DRQ and the corrections of recursive
reduction quadrature (RRQ)~\cite{jiang2026cpam} on the stellarator, timed
on one core of the same machine on the meshes of
\cref{tab:stellarator-throughput}. The throughputs, in surface nodes per second, are those of the local
parts of $\Sop$ and $\Dop$ (DRQ) and of the construction of the
corresponding sparse correction matrices (RRQ).  The errors of RRQ are from~\cite[Sec.~5.3]{jiang2026cpam}.}
\label{tab:rrq-comparison}
\setlength{\tabcolsep}{2.5pt}
{\footnotesize
\begin{tabular}{rrrrrrrr}
\toprule
 & & \multicolumn{2}{c}{$\Sop$} & \multicolumn{2}{c}{$\Dop$}
 & \multicolumn{2}{c}{$E_\infty$} \\
\cmidrule(lr){3-4}\cmidrule(lr){5-6}\cmidrule(lr){7-8}
$p$ & $\Nbdy$ & DRQ & RRQ & DRQ & RRQ & DRQ & RRQ \\
\midrule
$4$ & $44280$ & $3.47\times10^{5}$ & $4.00\times10^{4}$ & $3.79\times10^{5}$ & $4.17\times10^{4}$ & $3.2\times10^{-4}$ & $1.1\times10^{-4}$ \\
$6$ & $93030$ & $1.80\times10^{5}$ & $2.71\times10^{4}$ & $1.80\times10^{5}$ & $2.83\times10^{4}$ & $6.7\times10^{-6}$ & $2.1\times10^{-5}$ \\
$8$ & $358776$ & $1.59\times10^{5}$ & $1.84\times10^{4}$ & $1.57\times10^{5}$ & $1.94\times10^{4}$ & $2.3\times10^{-7}$ & $2.8\times10^{-7}$ \\
$10$ & $548130$ & $1.02\times10^{5}$ & $9.72\times10^{3}$ & $9.92\times10^{4}$ & $1.12\times10^{4}$ & $2.0\times10^{-8}$ & $3.1\times10^{-8}$ \\
$12$ & $1381536$ & $7.20\times10^{4}$ & $5.88\times10^{3}$ & $6.93\times10^{4}$ & $7.16\times10^{3}$ & $8.0\times10^{-10}$ & $7.6\times10^{-10}$ \\
$14$ & $2902830$ & $6.25\times10^{4}$ & $4.54\times10^{3}$ & $6.00\times10^{4}$ & $5.58\times10^{3}$ & $3.6\times10^{-11}$ & $9.7\times10^{-12}$ \\
\bottomrule
\end{tabular}
}
\end{table}

The stellarator, with its regions of high curvature, is the benchmark
of~\cite[Sec.~5.3]{jiang2026cpam} for on surface evaluation.  On the
meshes of \cref{sec:num-gaussian}, \cref{fig:stellarator-timing} shows
the times of the local parts, and \cref{tab:stellarator-throughput}
lists the throughputs and errors on the meshes
used there.  The time of the local part grows
linearly with $\Npat$ and is less than half of the total time.

\Cref{tab:rrq-comparison} compares the local parts with the corrections of~\cite{jiang2026cpam}
on these meshes.  We timed that code on the same core and report the
time to construct its sparse correction matrices, as
in~\cite[Sec.~5.3]{jiang2026cpam}.  This time excludes the search for
targets near each patch, which the local parts of DRQ include.  While the
errors of the two schemes differ by at most a factor of four, the local
parts of DRQ are several times faster than the construction of these
matrices and about an order of magnitude faster at the higher
orders.  This comparison concerns a single evaluation, whereas in later
evaluations on the same surface both schemes can reuse their sparse
matrices (\cref{sec:complexity}).

\subsubsection{Evaluation off the surface: interlocking tori}
\label{sec:num-iltori}

\begin{figure}[ht]
\centering
\includegraphics[trim=139 87 132 71,clip,width=.45\textwidth]{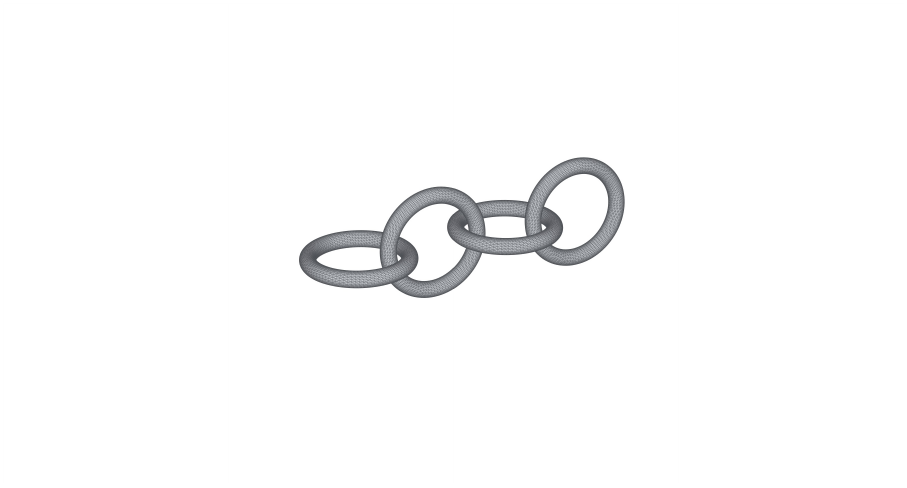}
\caption{Boundary formed by four interlocking tori.}
\label{fig:iltori-geometry}
\end{figure}

\begin{figure}[t]
\centering
\includegraphics[width=.9\textwidth]{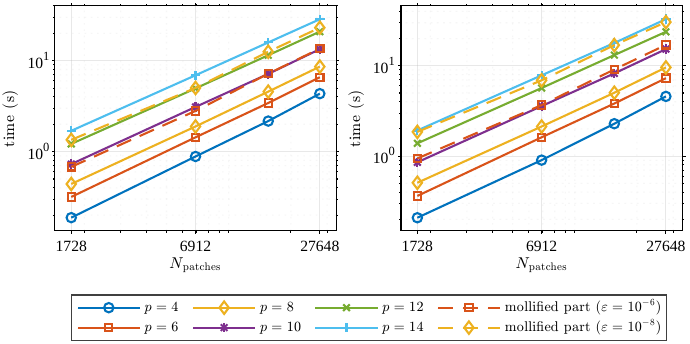}
\caption{Off surface evaluation on the grids of the interlocking tori: times of the local parts for $p=4,6,\ldots,14$ against
the number of patches.  The times include finding the closest points.  Left:
single layer potential.  Right: double layer potential.  The dashed curves show the mollified parts for $p=6$ with
$\eps=10^{-6}$ and for $p=8$ with $\eps=10^{-8}$.}
\label{fig:iltori-timing}
\end{figure}

\begin{table}[t]
\centering
\caption{Off surface evaluation on the $301^3$ grid of the
interlocking tori for $n=18$ ($N_t=27270871$, $N_t^{\rm loc}=382714$).
The throughputs are in targets per second, and those of the local parts count only the $N_t^{\rm loc}$ targets within $\dcut$ of the
surface.  The last column is the error $E_\infty$ of Green's
representation formula at the grid points.
}
\label{tab:iltori-throughput}
\setlength{\tabcolsep}{2.5pt}
{\footnotesize
\begin{tabular}{rrrrrrrr}
\toprule
$p$ & $X_{{\rm loc},\mathcal T}^{\Sop}$ & $X_{{\rm moll},\mathcal T}^{\Sop}$
& $X_{{\rm loc},\mathcal T}^{\Dop}$ & $X_{{\rm moll},\mathcal T}^{\Dop}$
& $X_{\mathcal T}^{\Sop}$ & $X_{\mathcal T}^{\Dop}$ & $E_\infty$ \\
\midrule
$4$ & $1.77\times10^{5}$ & $7.74\times10^{6}$ & $1.67\times10^{5}$ & $6.74\times10^{6}$ & $4.31\times10^{6}$ & $3.92\times10^{6}$ & $2.4\times10^{-4}$ \\
$6$ & $1.12\times10^{5}$ & $3.79\times10^{6}$ & $1.00\times10^{5}$ & $2.99\times10^{6}$ & $2.43\times10^{6}$ & $2.01\times10^{6}$ & $1.1\times10^{-6}$ \\
$8$ & $8.38\times10^{4}$ & $2.17\times10^{6}$ & $7.60\times10^{4}$ & $1.61\times10^{6}$ & $1.54\times10^{6}$ & $1.21\times10^{6}$ & $6.9\times10^{-8}$ \\
$10$ & $5.35\times10^{4}$ & $1.40\times10^{6}$ & $4.64\times10^{4}$ & $9.96\times10^{5}$ & $9.98\times10^{5}$ & $7.53\times10^{5}$ & $4.7\times10^{-9}$ \\
$12$ & $3.33\times10^{4}$ & $1.07\times10^{6}$ & $2.91\times10^{4}$ & $7.66\times10^{5}$ & $7.26\times10^{5}$ & $5.52\times10^{5}$ & $1.0\times10^{-9}$ \\
$14$ & $2.41\times10^{4}$ & $5.80\times10^{5}$ & $2.14\times10^{4}$ & $3.97\times10^{5}$ & $4.30\times10^{5}$ & $3.13\times10^{5}$ & $1.3\times10^{-11}$ \\
\bottomrule
\end{tabular}
}

\end{table}

As in~\cite[Sec.~5.3]{jiang2026cpam}, we consider four interlocking tori
(\cref{fig:iltori-geometry}).  They have major radius $3$ and
minor radius $0.5$, their centers are $4.95$ apart in the $x$ direction,
and alternate tori are rotated by $\pi/2$.  Neighboring tori are $0.05$
apart, and many grid points lie close to two surfaces.
Each torus is discretized by dividing its rectangular parameter domain
into $n\times6n$ rectangles and splitting each rectangle into two
triangles, which gives $\Npat=48n^2$.  The targets are the $N_t$ points of
the Cartesian grid with $n_g^3$ points on $[-5,20]\times[-6,6]\times[-6,6]$
that lie off the surface, inside and outside the tori.  The pairs
$(n,n_g)$ are $(6,101)$, $(12,201)$, $(18,301)$, and $(24,401)$.  We
measure the error in Green's representation formula, in which
$\Dop[u]-\Sop[\partial_\nu u]$ equals $u$ outside the tori and $0$ inside.
The field $u$ is that of four point sources inside the tori, at the
points $\y_j$ and with the strengths $q_j$ given by
\[
\ba
 \y_j&=(3,.1,.125),\ (1.95,-.125,-1/12),\ (12.9,.1,.125),\
 (11.85,-.125,-1/12),\\
 q_j&=5.89423745,\ 3.33548841,\ 5.92870287,\ 4.35694436.
\ea
\]
Here $g=u$, and the maximum of $|g|$ is taken over the grid points
outside the tori.

\Cref{fig:iltori-timing} shows the times of the local parts, and
\cref{tab:iltori-throughput} lists the throughputs and the errors for
$n=18$.  The time of the local part grows linearly with $\Npat$, as does
the number $N_t^{\rm loc}$ of targets within $\dcut$ of the surface.  For
$n=18$, fewer than two percent of the grid points lie within $\dcut$ of
the surface, and the whole evaluation takes less than twice as long as
its mollified part.

\begin{table}[t]
\centering
\caption{On surface evaluation on the adaptive mesh of the warped
torus refined toward a point source, with the base mesh $n=5$
($\Npat=10647$).  The throughputs are as in
\cref{tab:stellarator-throughput}, and the last column is the error
$E_\infty$ of the exterior Green's identity.}
\label{tab:adaptive}
\setlength{\tabcolsep}{2.5pt}
{\footnotesize
\begin{tabular}{rrrrrrrrr}
\toprule
$p$ & $\Nbdy$ & $X_{{\rm loc},\bdy}^{\Sop}$ & $X_{{\rm moll},\bdy}^{\Sop}$
& $X_{{\rm loc},\bdy}^{\Dop}$ & $X_{{\rm moll},\bdy}^{\Dop}$
& $X_\bdy^{\Sop}$ & $X_\bdy^{\Dop}$ & $E_\infty$ \\
\midrule
$4$ & $106470$ & $2.95\times10^{5}$ & $2.54\times10^{5}$ & $3.05\times10^{5}$ & $1.72\times10^{5}$ & $1.36\times10^{5}$ & $1.10\times10^{5}$ & $8.6\times10^{-5}$ \\
$6$ & $223587$ & $1.58\times10^{5}$ & $1.14\times10^{5}$ & $1.55\times10^{5}$ & $7.79\times10^{4}$ & $6.61\times10^{4}$ & $5.18\times10^{4}$ & $3.4\times10^{-7}$ \\
$8$ & $383292$ & $1.41\times10^{5}$ & $7.65\times10^{4}$ & $1.38\times10^{5}$ & $5.24\times10^{4}$ & $4.96\times10^{4}$ & $3.79\times10^{4}$ & $2.4\times10^{-8}$ \\
$10$ & $585585$ & $9.21\times10^{4}$ & $4.91\times10^{4}$ & $8.89\times10^{4}$ & $3.50\times10^{4}$ & $3.20\times10^{4}$ & $2.51\times10^{4}$ & $2.7\times10^{-9}$ \\
$12$ & $830466$ & $6.66\times10^{4}$ & $4.65\times10^{4}$ & $6.37\times10^{4}$ & $3.37\times10^{4}$ & $2.74\times10^{4}$ & $2.20\times10^{4}$ & $2.1\times10^{-9}$ \\
$14$ & $1117935$ & $5.83\times10^{4}$ & $3.29\times10^{4}$ & $5.65\times10^{4}$ & $2.26\times10^{4}$ & $2.10\times10^{4}$ & $1.61\times10^{4}$ & $1.3\times10^{-9}$ \\
\bottomrule
\end{tabular}
}
\end{table}

\subsection{Adaptive meshes}
\label{sec:num-adaptive}

We test the scheme of \cref{sec:adaptive} for convergence on a mesh
refined toward a singularity near the surface and for efficiency in an
iterative solver on a mesh of a geometry with many multiscale features.
On both meshes, the patches of level $0$ have the cutoff
$\dcut_0=2\eta h$, where $h$ is computed as for a quasi-uniform mesh after
the size of each patch is multiplied by $2^{\ell_j}$.

\subsubsection{Refinement toward a source: a warped torus}
\label{sec:num-warped}

\begin{table}[t]
\centering
\caption{Off surface evaluation on the $101^3$ grid around the
refined part of the warped torus, with the adaptive mesh of
\cref{tab:adaptive} ($N_t=1030296$, $N_t^{\rm loc}\approx73000$).  The
throughputs are as in \cref{tab:iltori-throughput}, and the last column is
the error $E_\infty$ of Green's representation formula at the grid
points.}
\label{tab:adaptive-near}
\setlength{\tabcolsep}{2.5pt}
{\footnotesize
\begin{tabular}{rrrrrrrr}
\toprule
$p$ & $X_{{\rm loc},\mathcal T}^{\Sop}$ & $X_{{\rm moll},\mathcal T}^{\Sop}$
& $X_{{\rm loc},\mathcal T}^{\Dop}$ & $X_{{\rm moll},\mathcal T}^{\Dop}$
& $X_{\mathcal T}^{\Sop}$ & $X_{\mathcal T}^{\Dop}$ & $E_\infty$ \\
\midrule
$4$ & $9.16\times10^{4}$ & $1.68\times10^{6}$ & $9.47\times10^{4}$ & $1.15\times10^{6}$ & $7.17\times10^{5}$ & $6.10\times10^{5}$ & $3.9\times10^{-4}$ \\
$6$ & $5.63\times10^{4}$ & $4.98\times10^{5}$ & $5.33\times10^{4}$ & $3.21\times10^{5}$ & $3.04\times10^{5}$ & $2.24\times10^{5}$ & $2.3\times10^{-6}$ \\
$8$ & $3.99\times10^{4}$ & $2.20\times10^{5}$ & $3.75\times10^{4}$ & $1.44\times10^{5}$ & $1.58\times10^{5}$ & $1.13\times10^{5}$ & $3.3\times10^{-8}$ \\
$10$ & $2.28\times10^{4}$ & $1.28\times10^{5}$ & $2.13\times10^{4}$ & $8.10\times10^{4}$ & $9.13\times10^{4}$ & $6.37\times10^{4}$ & $4.7\times10^{-9}$ \\
$12$ & $1.32\times10^{4}$ & $9.27\times10^{4}$ & $1.22\times10^{4}$ & $5.87\times10^{4}$ & $6.18\times10^{4}$ & $4.37\times10^{4}$ & $2.6\times10^{-9}$ \\
$14$ & $9.10\times10^{3}$ & $4.64\times10^{4}$ & $8.50\times10^{3}$ & $2.74\times10^{4}$ & $3.40\times10^{4}$ & $2.23\times10^{4}$ & $1.4\times10^{-9}$ \\
\bottomrule
\end{tabular}
}
\end{table}

We first consider the warped torus of~\cite[Sec.~5.2]{jiang2026cpam}.  With
the poloidal angle $u$ and the toroidal angle $v$, it has major radius $1$
and minor radius $\frac12+0.065\cos(5v+\nobreak3u)$.  A point source of
unit strength lies inside it, at distance $0.05$ from the surface on the
inward normal through the point with $(u,v)=(0.5,0.3)$.  For $n=1,\ldots,10$, the base mesh has $6n\times12n$ parameter
rectangles, each split into two triangles.  A patch is
divided into four by the midpoints of its edges in the parameter plane
while its diameter exceeds $r/n$, where $r$ is its distance from the
source.  The mesh is then 2:1 balanced (\cref{sec:adaptive}).  For the field $u$ of the source, we measure the error in the exterior
Green's identity $\Dop_{\rm pv}[u]-\Sop[\partial_\nu u]=\half u$ at the
surface nodes, with $g=u$.

\begin{figure}[t]
\centering
\includegraphics[width=.45\textwidth]{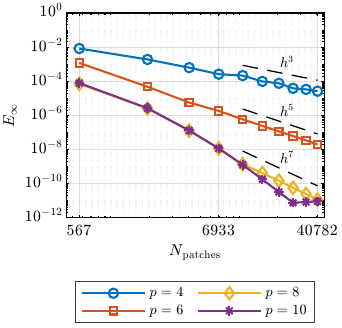}
\caption{On surface evaluation on the warped torus refined toward a
point source: the error $E_\infty$ of the exterior Green's identity
against the number of patches for the base meshes $n=1,\ldots,10$ and
$p=4,6,8,10$ with $\eps=10^{-12}$.  The finest patches have level $5$ on every
mesh.  The dashed lines show the order $p-1$ for $p=4,6,8$ in the mesh
size $h$, where $h^2$ is proportional to
$1/\Npat$.}
\label{fig:adaptive-convergence}
\end{figure}

\Cref{fig:adaptive-convergence} shows that the error decreases at about
order $p-1$ for $p\le8$, as for the double layer potential on the
sphere.  For $p\ge10$, the regularization error dominates, and the errors
for $p=12$ and $14$ (not shown) are close to those for $p=10$.  On the
base mesh $n=5$, both the mollified and the local parts run nearly as
fast as on the quasi-uniform meshes of the stellarator
(\cref{tab:stellarator-throughput,tab:adaptive}).

Off the surface, we evaluate both potentials at the points of the
$101^3$ grid on the box $[-0.5,2]\times[-0.5,2]\times[-1.25,1.25]$, which
contains the source and the finest patches.  We measure the error in
Green's representation formula as for the interlocking tori.  The whole
evaluation takes less than two and a half times as long as its
mollified part (\cref{tab:adaptive-near}).

\subsubsection{Multiscale geometries: a torus with pins}
\label{sec:num-pins}
\label{sec:num-wobbly}

\begin{figure}[t]
\centering
\includegraphics[width=.9\textwidth]{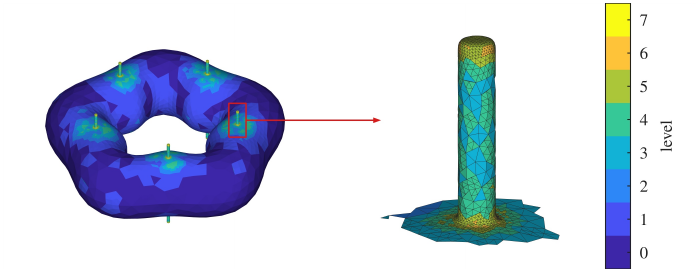}
\caption{The adaptive mesh of the torus with pins, colored by the
level of the patches.  Left: the whole surface.  Right: a close-up of
the pin in the red box, with the edges of the patches.}
\label{fig:wobbly-geometry}
\end{figure}

The mesh of \cref{fig:wobbly-geometry}
represents a torus with five lobes and ten thin pins of radius about
$0.05$, five on each side.  Its patches have degree $6$, and it is refined
until the mean curvature is resolved to about three digits.  The patch sizes range
over two orders of magnitude, and a quasi-uniform mesh at the smallest
size would have about $2\times10^7$ patches.  We give each patch the level
$\lfloor\log_2(r_{\max}/r_j)\rfloor$, where $r_j$ is the largest distance
from its center to its vertices and the midpoints of its edges, and $r_{\max}$ is the largest $r_j$. Balancing the mesh (\cref{sec:adaptive}) increases the number of
patches by about a sixth, and their levels range from $0$ to $7$.  We use the lowest order that represents the patches exactly, $p=7$.  The parameters are those of \cref{tab:parameters} for
$\eps=10^{-4}$ and $10^{-6}$, except that $p_{\rm sm}=7$ at
$\eps=10^{-4}$.  Three point sources of unit strength lie inside the surface, one in the
body of the torus and two on the axes of two pins.  For
their field $u$, we represent the solution of the exterior Dirichlet
problem as $u=(\Sop+\Dop)[\sig]$ and solve
$\half\sig+\Sop[\sig]+\Dop_{\rm pv}[\sig]=u$ on $\bdy$ by GMRES to the relative residual $10^{-2}\eps$.  With $g=u$, we measure the error above every sixteenth surface node at
the distances $\dcut_{\ell_j}/2$ and $2\dcut_{\ell_j}$,
where $\dcut_{\ell_j}$ is the cutoff of its patch.

\Cref{tab:wobbly} shows that GMRES needs twenty to twenty-five
iterations. Storing the sparse matrices requires about $6$~GB, and building them
takes about as long as two to three direct evaluations of the sums.  Applying them is
more than ten times faster than direct summation, and each matrix-vector
product costs little more than its DMK evaluation.  The matrices pay off after about
three iterations and halve the overall solution time.
At $\eps=10^{-6}$, the error is limited by gaps of up to
$3\times10^{-6}$ between adjacent patches of different sizes.

\begin{table}[t]
\centering
\caption{Exterior Dirichlet problem on the adaptive mesh of the torus with pins
($\Npat=36151$, $\Nbdy=1012228$, $p=7$) for $\eps=10^{-4}$ and $10^{-6}$.  The table lists the number
$n_{\rm it}$ of GMRES iterations, the error $E_\infty$ in the exterior
field, and the throughputs in surface nodes per second of DMK
($X_{\rm DMK}$) and of the direct sums of \cref{alg:main}, evaluated on the fly ($X_{\rm direct}$) or stored as sparse
matrices that are built once ($X_{\rm build}$) and applied in every
matrix-vector product ($X_{\rm apply}$).}
\label{tab:wobbly}
{\footnotesize
\begin{tabular}{rrrrrrr}
\toprule
$\eps$ & $n_{\rm it}$ & $X_{\rm DMK}$ & $X_{\rm direct}$ & $X_{\rm build}$
& $X_{\rm apply}$ & $E_\infty$ \\
\midrule
$10^{-4}$ & $20$ & $3.01\times10^{5}$ & $1.44\times10^{5}$ & $4.68\times10^{4}$ & $2.98\times10^{6}$ & $3.6\times10^{-4}$ \\
$10^{-6}$ & $25$ & $9.12\times10^{4}$ & $6.78\times10^{4}$ & $2.83\times10^{4}$ & $2.93\times10^{6}$ & $8.2\times10^{-5}$ \\
\bottomrule
\end{tabular}
}
\end{table}

\FloatBarrier

\section{Conclusions}
\label{sec:conclusions}

In this paper, we have presented DMK-accelerated regularized quadrature
(DRQ) for evaluating Laplace layer potentials on and near surfaces in
three dimensions.  DRQ is an extension of DMK, based on the observation
that the residual kernel that DMK sums directly for particle interactions
can be replaced by a regularized kernel whose near-field contribution can
be computed efficiently with high-order accuracy by integrating over a
small number of nearby patches.  A fully adaptive fast summation method
thus becomes, with a small change, a high-order algorithm for singular and
nearly singular surface integrals.  The
numerical results demonstrate that DRQ is about as accurate as recursive
reduction quadrature (RRQ) on the benchmarks of that state-of-the-art method and that its
local parts take a fraction of the time needed to construct the
corrections of RRQ.

The closest relatives of DRQ are the
kernel regularizations
of~\cite{beale2004grid,beale2024extrapolated,beale2025high,beale2016simple,faria2026hyper,siebor-tlupova,tbjcp},
in particular the high-order near surface regularization
of~\cite{beale2025high}.
The direct sums of DRQ near each target cover about a third of the area
that these earlier methods require for the same accuracy, because DRQ
uses the prolate window of DMK rather than a Gaussian.
Since these methods use a single regularization parameter for the entire
surface, the adaptivity of DRQ greatly broadens the range of applicability
of kernel regularization to the multiscale geometries that are common in
scientific and engineering applications.

It is straightforward to extend DRQ to the adjoint double layer and
hypersingular operators, the latter with a window that vanishes at the
cutoff (\cref{rem:flat-window}).  Since the Yukawa, Stokes, and
Helmholtz kernels have essentially the same singularities as the
Laplace kernels, DRQ extends to them as well, including in highly
oscillatory cases.  More generally, the regularization rests on
\cref{lem:local-expansion}, which holds for any radial kernel, and DMK
applies to a broad class of kernels~\cite{jiang2025cpam}.  DRQ therefore
also handles the power functions $r^{-\alpha}$ with $0<\alpha<2$ and the
logarithm $\log r$.

\section*{Acknowledgments}

We would like to thank Fredrik Fryklund at KTH Royal Institute of
Technology and Manas Rachh at the Indian Institute of Technology \mbox{Bombay}
for many useful discussions and for providing the
surface mesh for the torus with pins.  The Flatiron Institute is a division of
the Simons Foundation.

\bibliographystyle{siamplain}
\bibliography{fmm,journalnames}

\begin{thebibliography}{10}

\bibitem{finufft}
{\sc A.~H. Barnett, J.~Magland, and L.~af~Klinteberg}, {\em A parallel
  nonuniform fast {F}ourier transform library based on an ``exponential of
  semicircle'' kernel}, SIAM J. Sci. Comput., 41 (2019), pp.~C479--C504.

\bibitem{beale2004grid}
{\sc J.~T. Beale}, {\em A grid-based boundary integral method for elliptic
  problems in three dimensions}, SIAM J. Numer. Anal., 42 (2004), pp.~599--620.

\bibitem{beale2024extrapolated}
{\sc J.~T. Beale and S.~Tlupova}, {\em Extrapolated regularization of nearly
  singular integrals on surfaces}, Adv. Comput. Math., 50 (2024), p.~61.

\bibitem{beale2025high}
{\sc J.~T. Beale and S.~Tlupova}, {\em High order regularization of nearly
  singular surface integrals}, Adv. Comput. Math., 52 (2026), p.~72.

\bibitem{beale2016simple}
{\sc J.~T. Beale, W.~Ying, and J.~R. Wilson}, {\em A simple method for
  computing singular or nearly singular integrals on closed surfaces}, Commun.
  Comput. Phys., 20 (2016), pp.~733--753.

\bibitem{bern1994provably}
{\sc M.~Bern, D.~Eppstein, and J.~Gilbert}, {\em Provably good mesh
  generation}, J. Comput. System Sci., 48 (1994), pp.~384--409.

\bibitem{DMKcode}
{\sc R.~Blackwell, L.~Greengard, S.~Jiang, and D.~Malhotra}, {\em {DMK}
  {Software Library}}.
\newblock \url{https://github.com/flatironinstitute/dmk}, 2025.

\bibitem{brandt1990multilevel}
{\sc A.~Brandt and A.~A. Lubrecht}, {\em Multilevel matrix multiplication and
  fast solution of integral equations}, J. Comput. Phys., 90 (1990),
  pp.~348--370.

\bibitem{bremer_2012c}
{\sc J.~Bremer and Z.~Gimbutas}, {\em A {N}ystr\"om method for weakly singular
  integral operators on surfaces}, J. Comput. Phys., 231 (2012),
  pp.~4885--4903.

\bibitem{bremer_2013}
{\sc J.~Bremer and Z.~Gimbutas}, {\em On the numerical evaluation of the
  singular integrals of scattering theory}, J. Comput. Phys., 251 (2013),
  pp.~327--343.

\bibitem{bruno2001fast}
{\sc O.~P. Bruno and L.~A. Kunyansky}, {\em A fast, high-order algorithm for
  the solution of surface scattering problems: {B}asic implementation, tests,
  and applications}, J. Comput. Phys., 169 (2001), pp.~80--110.

\bibitem{Duffy}
{\sc M.~G. Duffy}, {\em Quadrature over a pyramid or cube of integrands with a
  singularity at a vertex}, SIAM J. Numer. Anal., 19 (1982), pp.~1260--1262.

\bibitem{nufft2}
{\sc A.~Dutt and V.~Rokhlin}, {\em Fast {F}ourier transforms for nonequispaced
  data}, SIAM J. Sci. Comput., 14 (1993), pp.~1368--1393.

\bibitem{nufft3}
{\sc A.~Dutt and V.~Rokhlin}, {\em Fast {F}ourier transforms for nonequispaced
  data. {II}}, Appl. Comput. Harmon. Anal., 2 (1995), pp.~85--100.

\bibitem{faria2026hyper}
{\sc L.~M. Faria, C.~P\'erez-Arancibia, and S.~Tlupova}, {\em High-order kernel
  regularization of singular and hypersingular {H}elmholtz boundary integral
  operators}, 2026.
\newblock arXiv:2604.14797.

\bibitem{jiang2025jcp2}
{\sc F.~Fryklund, L.~Greengard, S.~Jiang, and S.~Potter}, {\em A lightweight,
  geometrically flexible fast algorithm for the evaluation of layer and volume
  potentials}, J. Comput. Phys., 547 (2026), p.~114505.

\bibitem{gartner2026}
{\sc E.~F. G\"{a}rtner, F.~Fryklund, and A.-K. Tornberg}, {\em Fast unified
  evaluation of layer and volume potentials for the {2D} modified {H}elmholtz
  equation}, 2026.
\newblock arXiv:2606.28865.

\bibitem{Greengard-thesis-1987}
{\sc L.~Greengard}, {\em The Rapid Evaluation of Potential Fields in Particle
  Systems}, PhD thesis, Yale University, New Haven, CT, 1987.

\bibitem{greengard_jiang_wang_heat}
{\sc L.~Greengard, S.~Jiang, and J.~Wang}, {\em Fast integral equation methods
  for the heat equation in stationary and moving geometries}.
\newblock In preparation, 2026.

\bibitem{greengard2021fast}
{\sc L.~Greengard, M.~O'Neil, M.~Rachh, and F.~Vico}, {\em Fast multipole
  methods for the evaluation of layer potentials with locally-corrected
  quadratures}, J. Comput. Phys.: X, 10 (2021), p.~100092.

\bibitem{GrRo-fmm-1987}
{\sc L.~Greengard and V.~Rokhlin}, {\em A fast algorithm for particle
  simulations}, J. Comput. Phys., 73 (1987), pp.~325--348.

\bibitem{greengard1990cpam}
{\sc L.~Greengard and J.~Strain}, {\em A fast algorithm for the evaluation of
  heat potentials}, Comm. Pure Appl. Math., 43 (1990), pp.~949--963.

\bibitem{hackbusch-h-1999}
{\sc W.~Hackbusch}, {\em A sparse matrix arithmetic based on
  $\mathcal{H}$-matrices. {Part I}: Introduction to $\mathcal{H}$-matrices},
  Computing, 62 (1999), pp.~89--108.

\bibitem{ho2016cpam1}
{\sc K.~L. Ho and L.~Ying}, {\em Hierarchical interpolative factorization for
  elliptic operators: Integral equations}, Comm. Pure Appl. Math., 69 (2016),
  pp.~1314--1353.

\bibitem{DRQcode}
{\sc S.~Jiang}, {\em {DRQ}: {DMK}-accelerated regularized quadrature for
  {L}aplace layer potentials in three dimensions}.
\newblock \url{https://github.com/flatironinstitute/drq}, 2026.

\bibitem{jiang2025cpam}
{\sc S.~Jiang and L.~Greengard}, {\em A dual-space multilevel kernel-splitting
  framework for discrete and continuous convolution}, Comm. Pure Appl. Math.,
  78 (2025), pp.~1086--1143.

\bibitem{jiang2026cpam}
{\sc S.~Jiang and H.~Zhu}, {\em Recursive reduction quadrature for the
  evaluation of {L}aplace layer potentials in three dimensions}, Comm. Pure
  Appl. Math.,  (2026), p.~e70057, \url{https://doi.org/10.1002/cpa.70057}.

\bibitem{klockner_2013}
{\sc A.~Kl{\"o}ckner, A.~Barnett, L.~Greengard, and M.~O'Neil}, {\em Quadrature
  by expansion: {A} new method for the evaluation of layer potentials}, J.
  Comput. Phys., 252 (2013), pp.~332--349.

\bibitem{koornwinder_1975}
{\sc T.~Koornwinder}, {\em Two-variable analogues of the classical orthogonal
  polynomials}, in Theory and Application of Special Functions, R.~A. Askey,
  ed., Academic Press, New York, 1975, pp.~435--495.

\bibitem{kress_2014}
{\sc R.~Kress}, {\em {Linear Integral Equations}}, vol.~82 of Applied
  Mathematical Sciences, Springer, New York, 3rd~ed., 2014.

\bibitem{li09}
{\sc J.-R. Li and L.~Greengard}, {\em High order accurate methods for the
  evaluation of layer heat potentials}, SIAM J. Sci. Comput., 31 (2009),
  pp.~3847--3860.

\bibitem{minden-str_scel-2017}
{\sc V.~Minden, K.~L. Ho, A.~Damle, and L.~Ying}, {\em A recursive
  skeletonization factorization based on strong admissibility}, Multiscale
  Model. Simul., 15 (2017), pp.~768--796.

\bibitem{osipov2013}
{\sc A.~Osipov, V.~Rokhlin, and H.~Xiao}, {\em Prolate Spheroidal Wave
  Functions of Order Zero: Mathematical Tools for Bandlimited Approximation},
  vol.~187 of Applied Mathematical Sciences, Springer, New York, 2013.

\bibitem{phillips1997}
{\sc J.~R. Phillips and J.~K. White}, {\em A precorrected-{FFT} method for
  electrostatic analysis of complicated 3-{D} structures}, IEEE Trans.
  Comput.-Aided Des. Integr. Circuits Syst., 16 (1997), pp.~1059--1072.

\bibitem{nufft8}
{\sc D.~Potts, G.~Steidl, and M.~Tasche}, {\em Fast {F}ourier transforms for
  nonequispaced data: {A} tutorial}, in Modern Sampling Theory: Mathematics and
  Applications, J.~J. Benedetto and P.~J. S.~G. Ferreira, eds., Birkh\"auser,
  Boston, 2001, pp.~247--270.

\bibitem{saad-gmres-1986}
{\sc Y.~Saad and M.~H. Schultz}, {\em {GMRES}: A generalized minimal residual
  algorithm for solving nonsymmetric linear systems}, SIAM J. Sci. Statist.
  Comput., 7 (1986), pp.~856--869.

\bibitem{siebor-tlupova}
{\sc J.~Siebor and S.~Tlupova}, {\em Localized evaluation and fast summation in
  the extrapolated regularization method for integrals in {S}tokes flow}, 2025.
\newblock arXiv:2507.00156.

\bibitem{strain92}
{\sc J.~Strain}, {\em Fast potential theory. {II}. {L}ayer potentials and
  discrete sums}, J. Comput. Phys., 99 (1992), pp.~251--270.

\bibitem{stroud1971}
{\sc A.~H. Stroud}, {\em Approximate Calculation of Multiple Integrals},
  Prentice-Hall, Englewood Cliffs, NJ, 1971.

\bibitem{tbjcp}
{\sc S.~Tlupova and J.~T. Beale}, {\em Regularized single and double layer
  integrals in 3{D} {S}tokes flow}, J. Comput. Phys., 386 (2019), pp.~568--584.

\bibitem{vioreanu_2014}
{\sc B.~Vioreanu and V.~Rokhlin}, {\em Spectra of multiplication operators as a
  numerical tool}, SIAM J. Sci. Comput., 36 (2014), pp.~A267--A288.

\bibitem{wang2019acom}
{\sc J.~Wang and L.~Greengard}, {\em Hybrid asymptotic/numerical methods for
  the evaluation of layer heat potentials in two dimensions}, Adv. Comput.
  Math., 45 (2019), pp.~847--867.

\bibitem{jiang2019arxiv}
{\sc J.~Wang, L.~Greengard, S.~Jiang, and S.~Veerapaneni}, {\em Fast integral
  equation methods for linear and semilinear heat equations in moving domains},
  2019.
\newblock arXiv:1910.00755.

\bibitem{WuMartinsson2021}
{\sc B.~Wu and P.-G. Martinsson}, {\em Corrected trapezoidal rules for boundary
  integral equations in three dimensions}, Numer. Math., 149 (2021),
  pp.~1025--1071.

\bibitem{WuMartinsson2023}
{\sc B.~Wu and P.-G. Martinsson}, {\em A unified trapezoidal quadrature method
  for singular and hypersingular boundary integral operators on curved
  surfaces}, SIAM J. Numer. Anal., 61 (2023), pp.~2182--2208.

\bibitem{xiao2001prolate}
{\sc H.~Xiao, V.~Rokhlin, and N.~Yarvin}, {\em Prolate spheroidal
  wavefunctions, quadrature and interpolation}, Inverse Problems, 17 (2001),
  pp.~805--838.

\end{thebibliography}

\end{document}